\documentclass[12pt]{amsart}
\usepackage[english]{babel}
\usepackage{amssymb,amscd}
\usepackage{amsmath}
\usepackage{mathtools}

\usepackage[all]{xy}
\usepackage{xcolor}

\usepackage{euscript}
\usepackage{amsmath}
\usepackage{ifpdf}

\usepackage{amsfonts}
\usepackage{mathrsfs}

\usepackage{amsmath}

\newtheorem{Theorem}{Theorem}[section]
\newtheorem{Lemma}[Theorem]{Lemma}
\newtheorem{Corollary}[Theorem]{Corollary}
\newtheorem{Proposition}[Theorem]{Proposition}

\newtheorem{Remark}[Theorem]{Remark}
\newtheorem{Example}[Theorem]{Example}

\newtheorem{Definition}[Theorem]{Definition}

\newtheorem{Question}[Theorem]{Question}
\newtheorem{Conjecture}[Theorem]{Conjecture}
\newcommand{\M}{\mathfrak{m}}

\def\sqr#1#2{{\vcenter{\hrule height.#2pt
\hbox{\vrule width.#2pt height#1pt \kern#1pt \vrule width.#2pt}
\hrule height.#2pt}}}

\def\qed{\hspace*{\fill} $\square$}

\begin{document}

\title[Dao numbers, blowup algebras, and a conjecture of Hanes]{Dao numbers of reductions, blowup algebras, and a conjecture of Hanes}

\author[C. B. Miranda-Neto]{Cleto B.~Miranda-Neto}
\address{Departamento de Matem\'atica, Universidade Federal da
Para\'iba, 58051-900 Jo\~ao Pessoa, PB, Brazil.}
\email{cleto@mat.ufpb.br}

\author{Douglas S.~Queiroz}
\address{Departamento de Matem\'atica, Universidade Federal de
Pernambuco, 50740-545 Recife, PE, Brazil.}
\email{douglas.squeiroz@ufpe.br}

\author[R. H. Trajano]{Rafael H.~Trajano}
\address{Departamento de Matem\'atica, Universidade Federal da
Para\'iba, 58051-900 Jo\~ao Pessoa, PB, Brazil.}
\email{rafaelparadoxo2@gmail.com}


\begin{abstract} We further develop the theory of Dao numbers over a local ring $(R, \mathfrak{m})$, mostly for reductions of $\mathfrak{m}$-primary ideals, together with connections to classical topics of interest such as blowup algebras (including the Castelnuovo--Mumford regularity of the Rees algebra), Ratliff--Rush closure, Hilbert coefficients and multiplicity. We also characterize Dao numbers in terms of the Rees property of certain product ideals. Finally, we settle a special case of Hanes' conjecture on the monotonicity of reduction numbers under flat local extensions.  

\end{abstract}

\maketitle

\section{Generalized fullness and Dao numbers}

This work continues the development of the theory of Dao numbers and its applications, initiated in 
\cite{CD} (see also \cite{ACD}), motivated by a question of H. Dao from \cite{Dao}, along with  connections to various important topics in commutative algebra. 

Throughout this paper, all rings are assumed to be commutative, unital and Noetherian. Our first goal is to produce a generalization of the notion of Dao number, which, as we might expect, demands a general (relative) notion of the full property of ideals. Later on, a number of applications of the resulting relative Dao numbers will be described.

\begin{Definition}
\label{GenElement}
\rm Let $(R, \mathfrak{m}, k)$ be a local ring with residue field $k = R/\mathfrak{m}$, and let $I$ be an ideal of $R$. An element $x \in I$ is called a \textit{general element} if its image in the $k$-vector space $V = I/\mathfrak{m}I$ lies in a specified non-empty Zariski-open subset $U \subset V$.
\end{Definition}

Following Vasconcelos \cite{VASC}, we  introduce the following natural concepts.

\begin{Definition}
\label{FullIdeals}
\rm Let $(R, \mathfrak{m}, k)$ be a local ring with infinite residue field $k$, and let $I, J$ be two ideals of $R$.
\begin{enumerate}
    \item[(a)] $I$ is called \textit{$J$-full} if there exists a general element $x \in J$ such that $IJ : x = I$.
    \item[(b)] $I$ is called \textit{full-$J$} if $I : J = I : x$ for a general element $x \in J$.
    \item[(c)] $I$ is called \textit{weakly $J$-full} if $IJ : J = I$.
\end{enumerate}
\end{Definition}

In the sequel, we present a series of properties involving the above notions.

\begin{Proposition}
\label{PropJfullWeakly}
Let $(R, \mathfrak{m}, k)$ be a local ring with $k$ infinite, and let $I, J$ be two ideals of $R$. If $I$ is $J$-full, then $I$ is weakly $J$-full.
\end{Proposition}
\begin{proof}
Since $I$ is $J$-full, there exists a general element $x \in J$ such that $IJ : x = I $. Thus,
$$I \subseteq IJ : J \subseteq IJ : x = I,$$
which forces $IJ : J = I$, as needed. \qed
\end{proof}

\begin{Proposition}
\label{carJfull}
Let $R$ be a local ring with infinite residue field. Let $I, J$ be ideals of $R$ and $n \ge 0$ be an integer. The following assertions are equivalent:
\begin{enumerate}
    \item[(a)] $IJ^{n+1}$ is full-$J$ and $IJ^n$ is weakly $J$-full.
    \item[(b)] $IJ^n$ is $J$-full.
\end{enumerate}
\end{Proposition}
\begin{proof}
(a) $\Rightarrow$ (b): Since $IJ^{n+1}$ is full-$J$, there exists a general element $x \in J$ such that $IJ^{n+1} : x = IJ^{n+1} : J$. Since $IJ^n$ is weakly $J$-full, we have $IJ^{n+1} : J = IJ^n$. Thus, $IJ^{n+1} : x = IJ^n$, which proves that $IJ^n$ is $J$-full.

(b) $\Rightarrow$ (a): If $IJ^n$ is $J$-full, then $IJ^n$ is weakly $J$-full by Proposition~\ref{PropJfullWeakly}, meaning $IJ^{n+1} : J = IJ^n$. Furthermore, by the definition of $J$-fullness, there exists a general element $x \in J$ such that $IJ^{n+1} : x  = IJ^n$. Combining these two equalities yields $IJ^{n+1} : x = IJ^{n+1} : J$, thus showing that $IJ^{n+1}$ is full-$J$. \qed
\end{proof}
\medskip

 \begin{Lemma}{\rm (\cite[Theorem 2.2]{Dao})}
Let $R$ be a local ring with infinite residue field. Let $J$ be an ideal of $R$ and $M\subseteq N$ be  finitely generated $R$-modules. Then, there is an integer $t>0$ such that, for a general element $x\in J$ and any given ideal $L$ with $x\in L\subseteq J$, there is an equality
$$J^{n + 1}M:_{N} L= (0:_{N}L)+J^{n}M \quad \mbox{for\, each}\quad n\ge t - 1.$$

 \end{Lemma}

 \begin{Lemma}{\rm (\cite[Corollary 2.2]{Dao})}
Let $R$ be a ring and $J,L, K$  ideals of $R$. Then, there is an integer $t>0$ such that
$$(L+J^{n + 1}K):J=(L:J)+J^{n}K \quad \mbox{for\, each}\quad n\ge t - 1.$$    
 \end{Lemma}

\begin{Proposition}
    Let $R$ be a local ring with infinite residue field and $I, J$ ideals of $R$. Let $(P)$ stand for exactly one of the following properties: $J$-full, full-$J$, and weakly $J$-full. The following assertions are equivalent:
\begin{enumerate}
    \item[(a)] $I$ satisfies $(P)$.
    \item[(b)] $I+KJ^{n}$ satisfies $(P)$ for all $n\gg 0$ and some {\rm (}equivalently, every{\rm )} ideal $K$.
\end{enumerate}

\end{Proposition}

\begin{proof}
    Consider $\overline{R}=\dfrac{R}{IJ}$, $\overline{K}=\dfrac{K+IJ}{IJ}$ and $x \in J$ a general element. According to Lemma 1.5, for $n\gg 0$ we can write
$$\dfrac{(IJ + KJ^{n+1}): x}{IJ}=\overline{K}\overline{J}^{n+1}:_{\overline{R}}x=(\overline{0}:_{\overline{R}} x)+\overline{K}\overline{J}^{n}=\dfrac{(IJ:x)+KJ^{n}}{IJ}.$$
Now suppose that $I$ is $J$-full. Then, for $n \gg 0$ we have
$$(I+KJ^{n})J:x=(IJ+KJ^{n+1}):x=(IJ:x)+KJ^{n}=I+KJ^{n},$$ that is, the ideal $I+KJ^{n}$ is $J$-full. Conversely, if $I+KJ^{n}$ is $J$-full for $n\gg 0$, then $$(IJ:x)+KJ^{n} = (I+KJ^{n})J:x = I+KJ^{n},$$ so that, in $R/I$, we have $(IJ:x)R/I\subseteq (KJ^{n})R/I=\left(\dfrac{K+I}{I}\right)\left(\dfrac{J+I}{I}\right)^{n}$ for all $n\gg 0$.  By Krull's intersection theorem, this yields $IJ:x=I$. 

For the weakly $J$-full case, the argument is exactly the same (replace $x$ with $J$).

 Finally, suppose $I$ is full-$J$. By Lemma 1.6, for $n \gg 0$ we have $$(I+KJ^{n+1}):J = (I:J)+KJ^{n} = (I:x)+KJ^{n} = (I+KJ^{n+1}):x,$$ thus proving that $I+KJ^{n+1}$ is full-$J$ for $n \gg 0$. Conversely, assuming $I+KJ^{n+1}$ is full-$J$ for $n \gg 0$, it follows that
 $$(I:x) + KJ^n \subseteq (I + KJ^{n + 1} ) : x = (I + KJ^{n + 1} ) : J = (I:J) + KJ^n \subseteq (I:x) + KJ^n.$$
 Working in  $R/(I:J)$ (note we can suppose $J \nsubseteq I$), we have $(I:x)R/(I:J)\subseteq (KJ^{n})R/(I:J)$ for $n\gg0$, which, by Krull's intersection theorem, gives  $I:J=I:x$, as needed.
\qed
\end{proof}

\medskip

Applying the proposition above with $I=\langle0\rangle$, we immediately derive the following result.

\begin{Corollary}
    Let $R$ be a local ring with infinite residue field and $J, K$ be ideals of $R$. The following assertions are equivalent:
\begin{enumerate}
    \item[(a)] $J$ contains a regular element.
    \item[(b)] $KJ^{n}$ is $J$-full for all $n\gg 0$ and some {\rm (}equivalently, every{\rm )} ideal $K$. 
    \item[(c)] $KJ^{n}$ is weakly $J$-full for all $n\gg 0$ and some {\rm (}equivalently, every{\rm )} ideal $K$.
\end{enumerate}
\end{Corollary}

The above corollary enables us to consider the following generalizations of the invariants introduced by Dao in \cite{Dao} and developed in \cite{ACD, CD}.

\begin{Definition} \rm
    Let $R$ be a local ring with infinite residue field, and $J$ an ideal of $R$ containing a regular element. For any ideal $I\subset R$, we define:
    \begin{eqnarray}
\mathfrak{d}_{1J}(I) & = & {\rm min} \{t \geq 0 \mid \mbox{$IJ^{n}$  is $J$-full  for  all  $n \geq t$\}}; \nonumber \\
\mathfrak{d}_{2J}(I) & = & {\rm min} \{t \geq 0 \mid \mbox{$IJ^{n}$  is full-$J$  for  all  $n \geq t$\}}; \nonumber \\
\mathfrak{d}_{3J}(I) & = & {\rm min} \{t \geq 0 \mid \mbox{$IJ^{n}$  is weakly $J$-full  for  all  $n \geq t$\}}. \nonumber
\end{eqnarray}

\noindent These numbers are called \textit{Dao numbers}.
\end{Definition}

\begin{Remark}\label{rmkDao} \rm
   From the definitions and the preceding discussions it follows that $\mathfrak{d}_{1J}(I)\ge \operatorname{max}\{\mathfrak{d}_{2J}(I),\mathfrak{d}_{3J}(I)\}$.
\end{Remark}

The following result generalizes \cite[Proposition 2.2]{CD}, which is the case $J=\mathfrak{m}$. 

\begin{Proposition} \label{daoinequality}
Let $R$ be a local ring with infinite residue field, and let $J$ be an ideal of $R$ containing a regular element. Then, for any ideal $I \subset R$, we have
$$\mathfrak{d}_{2J}(I) \le \mathfrak{d}_{3J}(I) = \mathfrak{d}_{1J}(I).$$
\end{Proposition}

\begin{proof} Let $t=\mathfrak{d}_{1J}(I)$. If $\mathfrak{d}_{2J}(I)>\mathfrak{d}_{3J}(I)$ then, by Remark \ref{rmkDao},  $t\ge \mathfrak{d}_{2J}(I)$, so $t-1\ge \mathfrak{d}_{3J}(I)$. So $IJ^{t}$ is full-$J$ and $IJ^{t-1}$ is weakly $J$-full, while on the other hand Proposition \ref{carJfull} yields that $IJ^{t - 1}$ is $J$-full, a contradiction. 

Now we prove that $\mathfrak{d}_{1J}(I)=\mathfrak{d}_{3J}(I)$. For all $l \geq \mathfrak{d}_{3J}(I)\ge \mathfrak{d}_{2J}(I)$ we have that $IJ^{l+1}$ is full-$J$, and clearly $IJ^{l}$ is weakly $J$-full. Proposition \ref{carJfull} now implies that $IJ^{l}$ is $J$-full and consequently $\mathfrak{d}_{3J}(I)\ge \mathfrak{d}_{1J}(I)$. By Remark \ref{rmkDao}, equality holds. \qed
\end{proof}
\medskip

We close this section with the following observation regarding $J$-full ideals.

\begin{Proposition} Let $R$ be a local ring with infinite residue field and $J$ an ideal of $R$ containing a regular element. Then, for every ideal $L$ and every $J$-full ideal $K$, the ideal $K:L$ is $J$-full. In particular, $IJ^{\mathfrak{d}_{1J}(I)}:L$ is $J$-full.

\end{Proposition}
\begin{proof}
    Pick a general element $x\in J$ such that $KJ:x=K$. Let $y\in ((K:L)J):x$. Then $xy \in (K:L)J\subset KJ:L$, and hence $y\in (KJ:L):x=(KJ:x):L=K:L$. For the particular assertion, take $K=IJ^{\mathfrak{d}_{1J}(I)}$, which is $J$-full by definition. \qed
\end{proof}

\section{Upper Bounds for Dao Numbers}

 Dao \cite{Dao} asks whether it is possible to find good  bounds for Dao numbers. In this section, we provide answers within the generalized setting developed in this paper.

\subsection{Products in 2-dimensional regular rings} In our first result, we are still within Dao's original setting where $R$ is a 2-dimensional regular local ring and $J = \mathfrak{m}$.

\begin{Proposition}\label{prod} Let $(R, \mathfrak{m})$ be a $2$-dimensional regular local ring with infinite residue field. Let $I_{1},\ldots, I_{s}$ be $\mathfrak{m}$-primary ideals of $R$. Then, $$\mathfrak{d}_{r\mathfrak{m}}\left(\prod_{i=1}^{s}I_{i}\right)\le s\cdot \operatorname{max}\left\{\mathfrak{d}_{r\mathfrak{m}}(I_{i})\right\}_{i=1}^{s}, \quad r=1, 2, 3.$$     
\end{Proposition}
\begin{proof} Let $I=\prod_{i=1}^{s}I_{i}$. In the present context of a regular ring of dimension 2, it follows from \cite[Proposition 4.4]{Dao} that $\mathfrak{d}_{1\mathfrak{m}}(I)=\mathfrak{d}_{2\mathfrak{m}}(I)=\mathfrak{d}_{3\mathfrak{m}}(I)$. Therefore, it suffices to prove the $\mathfrak{m}$-full case (i.e., $r=1$). Let $n=\operatorname{max}\{\mathfrak{d}_{1\mathfrak{m}}(I_{i})\}_{i=1}^{s}$. So, $I_{i}\mathfrak{m}^{n+j}$ is $\mathfrak{m}$-full for every $j\ge 0$. Using \cite[Theorem 14.1.10]{HUNE} we conclude that the product  $$I_1\mathfrak{m}^{n}\cdots I_{s - 1}\mathfrak{m}^{n}I_s\mathfrak{m}^{n+j} = I_{1}\cdots I_{s-1}I_{s}\mathfrak{m}^{ns+j} = I\mathfrak{m}^{ns+j}$$ is $\mathfrak{m}$-full for every $j\ge 0$, i.e., ${\mathfrak{d}}_{1\mathfrak{m}}(I)\leq sn$. \qed
\end{proof}

\medskip

The next example shows that this upper bound is not optimal.    

\begin{Example}\rm In $k[\![X,Y]\!]$ ($k$ is an infinite field), consider $\mathfrak{m}=\langle X,Y \rangle$ and $I=\langle X^{r}, Y^{r}\rangle $ with $r\geq 2$. According to \cite[Example 4.1]{Dao}, we have $\mathfrak{d}_{3\mathfrak{m}}(I)=r-1$. Since $R$ is regular, it follows from \cite[Corollary 3.11]{CD} that $\mathfrak{d}_{3\mathfrak{m}}(\mathfrak{m})=0 $. However, $$\mathfrak{d}_{3\mathfrak{m}}(I\mathfrak{m})=r-2 < 2(r-1)=2\cdot \operatorname{max}\{\mathfrak{d}_{3\mathfrak{m}}(I), \mathfrak{d}_{3\mathfrak{m}}(\mathfrak{m})\}.$$    
\end{Example}

\begin{Question}\rm In the setting of Proposition \ref{prod}, is it true that $$\mathfrak{d}_{r\mathfrak{m}}\left(\prod_{i=1}^{s}I_{i}\right)\le \sum_{i=1}^s\mathfrak{d}_{r\mathfrak{m}}(I_{i})$$ for each $r=1, 2, 3$?
    
\end{Question}

\subsection{Reduction number and Ratliff--Rush closure}
Let us recall the definitions of some classical numerical invariants that will be involved in upper bounds for Dao numbers.

\begin{Definition}\label{rednumb}\rm Given ideals $I\subseteq J$ in a ring $R$, the ideal $I$ is said to be a \textit{reduction} of $J$ if there exists a positive integer $m$ such that $IJ^{m}=J^{m+1}$. A reduction $I$ is \textit{minimal} if it is minimal with respect to inclusion. If $I$ is a reduction of $J$, the \textit{reduction number of $J$ with respect to $I$} is defined as
$$r_{I}(J) =  \operatorname{min}\{s\geq 0 \mid IJ^{s}=J^{s+1}\},$$
and the \textit{reduction number of $J$} is
$$r(J) = \operatorname{min}\{r_{I}(J) \mid \text{$I$ is a minimal reduction of $J$}\}.$$

Finally,  $r(J)$ is said to be \textit{independent} if $r(J)=r_{I}(J)$ for every minimal reduction $I$ of $J$. For instance, according to \cite{Rossi-Swanson}, if $J$ has a principal reduction (i.e., if there exists $x\in J$ such that $J^{n+1}=xJ^{n}$ for some $n\in \mathbb{N}$) and contains a nonzerodivisor, then $r(J)$ is independent.
\end{Definition}

\begin{Definition}\rm Let $R$ be a ring and $I$ an ideal of $R$. The \textit{Ratliff--Rush closure of $I$}, denoted by $\widetilde{I}$, is defined as
$$\widetilde{I} = \bigcup_{n\ge 1} I^{n+1}:I^{n}.$$ The ideal $I$ is said to be \textit{Ratliff--Rush closed} if $\widetilde{I}=I$. For instance, if $I$ contains a nonzerodivisor and is integrally closed, then $I$ is Ratliff--Rush closed.
 \end{Definition}
 
 If $I$ contains a nonzerodivisor, it is well-known that $\widetilde{I}$ is the largest ideal that shares with $I$ the same sufficiently high powers; in other terms, $I^{t}$ is Ratliff--Rush closed  for all $t \gg 0$. It thus makes sense to consider the integer
$$s(I)\coloneq \operatorname{min}\{m \geq 1 \mid \widetilde{I^{t}}=I^{t} \,\,\, \text{for all \,$t \ge m $} \}. $$

\begin{Lemma}\label{rrlemma} {\rm (\cite[Proposition 2.2]{Nag})}
    Let $R$ be a ring and $K$ a proper ideal of $R$ containing a regular element. Then, for any integer $n\ge 1$, the ideal $\widetilde{K^{n}}$ is the eventual stable value of the chain
$$K^{n+1}:K \subseteq K^{n+2}: K^{2}\subseteq \cdots $$
\end{Lemma}

\begin{Proposition}
Let $R$ be a local ring with infinite residue field. Let $J, L$ be ideals of $R$ containing regular elements, with reductions $I$ and $K$, respectively. Then,
$$\mathfrak{d}_{3JL}(I) \le \max \{\mathfrak{d}_{3JL}(J), r_I(J)\} \quad \text{and} \quad \mathfrak{d}_{3JL}(K) \le \max \{\mathfrak{d}_{3JL}(L), r_K(L)\}.$$
\end{Proposition}

\begin{proof} For every $m \geq \max \{\mathfrak{d}_{3JL}(J), r_I(J)\}$, we have $IJ^m=J^{m+1}$ and $IJ^{m+1}=J^{m+2}$. Therefore,
$$I(JL)^{m+1}:JL=J(JL)^{m+1}:JL=J(JL)^m=I(JL)^m.$$ Consequently, $\mathfrak{d}_{3JL}(I) \le \max \{\mathfrak{d}_{3JL}(J), r_I(J)\}$, and symmetrically for $\mathfrak{d}_{3JL}(K)$. \qed
\end{proof}

\medskip

The following result generalizes \cite[Theorem 3.4]{CD} and will be applied several times throughout this paper.

\begin{Proposition}\label{propdaoalpha}
    Let $J$ be a proper ideal containing a nonzerodivisor in a local ring with infinite residue field, and let $I$ be a reduction of $J$. Then,
$$\mathfrak{d}_{2J}(I)\leq \mathfrak{d}_{1J}(I)=\mathfrak{d}_{3J}(I)=\operatorname{max}\{r_{I}(J), s(J)-1\}.$$

\end{Proposition}

\begin{proof} Set $\alpha\coloneq \operatorname{max}\{r_{I}(J), s(J)-1\}$. By Proposition \ref{daoinequality}, it suffices to show that $\mathfrak{d}_{3J}(I)=\alpha$. First we prove
$$\widetilde{J^{n+1}}:J=\widetilde{J^{n}} \quad \mbox{for\, all} \quad n\geq 0.  $$ Since $J$ contains a regular element, Lemma \ref{rrlemma} implies 
$$\widetilde{J^{n}}=J^{n+r+1}:J^{r+1} \quad \text{and} \quad \widetilde{J^{n+1}}=J^{n+r+1}:J^{r} \quad \mbox{for\, all} \quad r\gg 0.$$
Therefore,
$$\widetilde{J^{n+1}}:J=(J^{n+r+1}:J^r):J=J^{n+r+1}:J^{r+1}=\widetilde{J^{n}}.$$
Now, take $j\ge \alpha$. Then,
$$IJ^{j+1}:J=J^{j+2}:J=\widetilde{J^{j+2}}:J=\widetilde{J^{j+1}}=J^{j+1}=IJ^{{j}},$$ which shows that $\mathfrak{d}_{3J}(I)\le \alpha$. To prove the reverse inequality, we consider two cases:

\begin{itemize}
    \item If $s(J)-1<r_I(J)$, then $\alpha=r_{I}(J)$. Thus,
    $$IJ^{\alpha-1}\neq J^{\alpha}=\widetilde{J^{\alpha}}=\widetilde{J^{\alpha +1}}:J=J^{\alpha+1}:J=IJ^{\alpha}:J, $$ which shows that $IJ^{\alpha-1}$ is not weakly $J$-full, and this gives $\mathfrak{d}_{3J}(I)\ge \alpha$.
    \medskip
    
    \item If $r_I(J)\leq s(J)-1$, then $s(J)=\alpha+1$. Suppose by way of contradiction that $\mathfrak{d}_{3J}(I)\le \alpha-1$. Consequently,
    $$IJ^{\alpha-1}=IJ^{\alpha}:J=J^{\alpha+1}:J=\widetilde{J^{\alpha+1}}:J=\widetilde{J^{\alpha}}.$$ Thus $\widetilde{J^{\alpha}}=IJ^{\alpha-1}\subseteq J^{\alpha}$, which implies $\widetilde{J^{\alpha}} = J^{\alpha}$, contradicting $s(J)=\alpha+1$.
\end{itemize}

 In both cases, we conclude that $\mathfrak{d}_{3J}(I)=\alpha$. \qed 
\end{proof}

\begin{Example}\rm In the local ring $k[\![X,Y]\!]$ ($k$ is a field), consider the ideals
 $$J=\langle X^{17-i}Y^{i} \mid i=0,1,3,5,13,14,16,17 \rangle$$ and $I=\langle X^{17}, Y^{17}\rangle$. Note $I$ is a reduction of $J$. According to \cite[Example 4.7]{{Rossi-Dinh-Trung}}, we have  $s(J)=4$ and $r_{I}(J)=3$. Hence, Proposition \ref{propdaoalpha} gives $\mathfrak{d}_{2J}(I) \le \mathfrak{d}_{1J}(I) = \mathfrak{d}_{3J}(I) = 3$.   
\end{Example}

\subsection{Blowup algebras}
In this subsection, we investigate the role of the associated graded ring as well as the Rees algebra (precisely, its Castelnuovo--Mumford regularity) as part of the theory of Dao numbers.

\begin{Definition}\label{a-inv}\rm Let $S = \bigoplus_{n \ge 0} S_n$ be a finitely generated standard graded algebra over a ring $S_0$ (by standard we mean that $S$ is generated by $S_1$ as an $S_0$-algebra), and let $S_+ = \bigoplus_{n > 0} S_n$ denote the ideal generated by all elements of $S$ of positive degree. For a graded $S$-module $H = \bigoplus_{n \in \mathbb{Z}} H_n$ satisfying $H_n = 0$ for all $n \gg 0$, we define
$$ a(H) \coloneq \max\{n \in \mathbb{Z} \mid H_n \neq 0\} $$
if $H \neq 0$, and set $a(H) \coloneq -\infty$ if $H = 0$. Now, for any integer $j \ge 0$, let $H^j_{S_+}(S)$ stand for the $j$-th local cohomology module of $S$ with respect to $S_+$. It is well known that $H^j_{S_+}(S)$ is a graded module with $(H^j_{S_+}(S))_n = 0$ for all $n \gg 0$, and thus $a(H^j_{S_+}(S)) < +\infty$. For simplicity, we set
$$a_j(S):=a(H^j_{S_+}(S)).$$

\end{Definition}

\begin{Definition}\rm Given an ideal $J$ of a ring $R$, the \textit{associated graded ring} of $J$ is the finitely generated standard graded $R/J$-algebra $$\mathcal{G}(J)=\displaystyle{\bigoplus_{n=0}^{\infty}}\dfrac{J^n}{J^{n+1}}=R/J \oplus J/J^2\oplus J^{2}/J^3\oplus \cdots.$$
\end{Definition}

The proposition below is also of independent interest.

\begin{Proposition} \label{prop:a1-rI-sJ}
Let $R$ be a Cohen--Macaulay local ring with infinite residue field. Let $J$ be an ideal of $R$ containing a nonzerodivisor, and let $I$ be a reduction of $J$. If $a_1(\mathcal{G}(J)) + 1 \le r_I(J)$, then $$s(J)  \le r_I(J) + 1.$$
\end{Proposition}
\begin{proof}
The result is clear if $\operatorname{depth}(\mathcal{G}(J)) \ge 1$, since in this case $s(J)=1$ (see \cite[Remark 1.6]{Rossi-Swanson}). So we may assume  $\operatorname{depth}(\mathcal{G}(J)) = 0$. By \cite[Theorem 5.2]{Equi}, it follows that $a_0(\mathcal{G}(J)) < a_1(\mathcal{G}(J))$, which implies $$\max\{a_0(\mathcal{G}(J)), a_1(\mathcal{G}(J)) + 1\} = a_1(\mathcal{G}(J)) + 1.$$ Let $x \in J$ be a superficial element of $J$. By the proof of \cite[Lemma 4.4(i)]{Trung}, we have $$J^{n+1} \cap \langle x \rangle = x J^n \quad \mbox{for\, all} \quad n \ge a_1(\mathcal{G}(J)) + 1.$$ We claim that $J^{n+1} : J = J^n$ for every such $n \ge a_1(\mathcal{G}(J)) + 1$. Indeed, for any ideal $L$ and any element $\ell \in L$, the inclusion $(0 : \ell) + L^n \subseteq L^{n+1} : \ell$ always holds. Now, since $J^{n+1} \cap \langle x \rangle = x J^n$, given any $y \in J^{n+1} : x$ we must have $yx \in J^{n+1} \cap \langle x \rangle = x J^n$. Thus, $yx = zx$ for some $z \in J^n$, which implies $y - z \in 0 : x$ and so $y = (y - z) + z \in (0 : x) + J^n$. Furthermore, observe that
$$J^n \subseteq J^{n+1} : J \subseteq J^{n+1} : x = (0 : x) + J^n.$$
Since $J$ contains a regular element and $x$ is a superficial element of $J$, $x$ is a nonzerodivisor in $R$, so that $0 : x = 0$. This yields $J^{n+1} : J = J^n$, and consequently, $\mathfrak{d}_{3J}(J) \le a_1(\mathcal{G}(J)) + 1$. On the other hand, $a_1(\mathcal{G}(J)) + 1 \le r_I(J)$ by hypothesis, which gives $\mathfrak{d}_{3J}(J) \le r_I(J)$ and then, using Proposition \ref{propdaoalpha},
$$s(J) - 1=\max\{s(J) - 1, 0\} =\max\{s(J) - 1, r_J(J)\} =\mathfrak{d}_{3J}(J)\le  r_I(J),$$
thus completing the proof. \qed
\end{proof}
\medskip

\begin{Definition} \label{defCMreg} \rm 
Let $S = \bigoplus_{n \ge 0} S_n$ be a finitely generated standard graded algebra over a ring $S_0$ (as in Definition \ref{a-inv}). The \emph{Castelnuovo--Mumford regularity} of  $S$ is
$$\operatorname{reg} S := \max \{ a_j(S) + j \mid j \ge 0 \}.$$
\end{Definition}

\begin{Definition} \label{defReesfiber}\rm
    For an ideal $J$ of a ring $R$, the \textit{Rees algebra} of $J$ is the standard graded $R$-algebra $$\mathcal{R}(J) = \displaystyle{\bigoplus_{n=0}^{\infty}}J^{n}=R\oplus J\oplus J^{2}\oplus \cdots.$$
\end{Definition}

The result below generalizes \cite[Theorem 3.10]{CD} (which deals with the case $J=\mathfrak{m}$).

\begin{Proposition}\label{daoreg} 
    Let $(R,\mathfrak{m})$ be a local ring with infinite residue field, and let $J$ be an ideal containing a nonzerodivisor. Let $I$ be a reduction of $J$. Then,
$$\mathfrak{d}_{2J}(I)\le\mathfrak{d}_{1J}(I)=\mathfrak{d}_{3J}(I)\le \operatorname{reg}\mathcal{R}(J)$$
\end{Proposition}

\begin{proof} It follows from \cite[Theorem 4.8]{Trung} that $\operatorname{reg} \mathcal{R}(J) \ge r_I(J)$. By \cite[Proposition 2.1(ii)]{Rossi-Dinh-Trung}, we have $s(J) \le \max\{\operatorname{reg} \mathcal{R}(J), 1\}$. We analyze the following possibilities:
\begin{itemize}
    \item If $\operatorname{reg} \mathcal{R}(J) = 0$, then $s(J) = 1$, which gives $s(J) - 1 = 0 = \operatorname{reg} \mathcal{R}(J)$.
    \item If $\operatorname{reg} \mathcal{R}(J) = 1$, then $s(J) \le 1$, which implies $s(J) - 1 \le 0 < 1 = \operatorname{reg} \mathcal{R}(J)$.
    \item If $\operatorname{reg} \mathcal{R}(J) > 1$, then $s(J) \le \operatorname{reg} \mathcal{R}(J)$, and thus $s(J) - 1 < \operatorname{reg} \mathcal{R}(J)$.
\end{itemize}
In all cases, we obtain $\operatorname{reg} \mathcal{R}(J) \ge s(J) - 1$. Consequently, 
$$\operatorname{reg} \mathcal{R}(J) \ge \max\{r_I(J), s(J) - 1\}.$$
By Proposition \ref{propdaoalpha}, we conclude that
$\mathfrak{d}_{2J}(I) \le \mathfrak{d}_{1J}(I) = \mathfrak{d}_{3J}(I) \le \operatorname{reg} \mathcal{R}(J),$ as required. \qed
\end{proof}

\begin{Example}\rm
    Let $J=\langle X^{r}, X^{r-a}Y^{a}, Y^{r} \rangle\subset k[\![X,Y]\!]$, where $k$ is an infinite field and $a, r$ are integers satisfying $1 \le a < r$. Let $I=\langle X^{r}, Y^{r}  \rangle$, which is a reduction of $J$. By \cite[Corollary 4.3]{Rossi-Dinh-Trung}, $$\operatorname{reg}\mathcal{R}(J)=r_{I}(J)=\dfrac{r}{\operatorname{gcd}(a,r)} - 1.$$ By Proposition \ref{propdaoalpha} and Proposition \ref{daoreg}, we have $$\mathfrak{d}_{2J}(I)\le \mathfrak{d}_{1J}(I)=\mathfrak{d}_{3J}(I)=\dfrac{r}{\operatorname{gcd}(a,r)} - 1.$$
\end{Example}

The next example shows that the condition that $I$ is a reduction of $J$ cannot be removed.

 \begin{Example} \rm
Let $I = \langle X^r, Y^r \rangle \subset k[\![X,Y]\!]$, with $r\geq 2$ and $k$ an infinite field. By \cite[Example 4.1]{Dao},  
$$\mathfrak{d}_{2\mathfrak{m}}(I) = \mathfrak{d}_{1\mathfrak{m}}(I) = \mathfrak{d}_{3\mathfrak{m}}(I) = r - 1.$$
However, since the ideal $\mathfrak{m} = \langle X,Y \rangle$ is generated by a $d$-sequence, \cite[Corollary 1.2]{Trung} yields $\operatorname{reg} \mathcal{R}(\mathfrak{m}) = 0$. Note $I$ is not a reduction of $\mathfrak{m}$.
\end{Example}

\begin{Proposition} \label{propbuchsbaum} Let $(R, \mathfrak{m})$ be a Buchsbaum local ring with  infinite residue field and $\operatorname{depth}(R) >0$. Let $J$ be an $\mathfrak{m}$-primary ideal. If $\operatorname{depth}\mathcal{G}(J) \ge \operatorname{dim}(R) - 1$, then
$$\mathfrak{d}_{2J}(I)\le\mathfrak{d}_{1J}(I)=\mathfrak{d}_{3J}(I)=r_{I}(J)=\operatorname{reg}\mathcal{R}(J)$$ for any minimal reduction  $I$ of $J$. In particular, $r(J)$ is independent.
\end{Proposition}
\begin{proof}
 By \cite[Theorem 3.5]{Rossi-Dinh-Trung} and the proof of  Proposition \ref{daoreg}, we have $$\operatorname{reg} \mathcal{R}(J) = r_I(J) \ge s(J) - 1.$$ Finally, applying Proposition \ref{propdaoalpha} yields the result. \qed
\end{proof}

\medskip

The condition $\operatorname{depth} \mathcal{G}(J) \ge \operatorname{dim}(R) - 1$ (which is typically referred to as $\mathcal{G}(J)$ being {\it almost Cohen--Macaulay}) is trivially satisfied if $\operatorname{dim}(R) = 1$. It thus follows the immediate consequence below, which generalizes \cite[Corollary 3.7]{CD}  to our generalized context on Dao numbers.

\begin{Corollary}\label{onedimbuchsbaum} Let $(R, \mathfrak{m})$ be a 1-dimensional Cohen--Macaulay local ring with infinite residue field. Let $J$ be an $\mathfrak{m}$-primary ideal of $R$ and $I$ a minimal reduction of $J$. Then,
$$\mathfrak{d}_{2J}(I)\le\mathfrak{d}_{1J}(I)=\mathfrak{d}_{3J}(I)=r_{I}(J)=\operatorname{reg}\mathcal{R}(J).$$
\end{Corollary}

\begin{Remark} \rm Recall that, for a local ring $(R, \mathfrak{m}, k)$ and an ideal $J$ of $R$, the \textit{special fiber ring} (or \textit{fiber cone}) of $J$ is the special fiber ring $\mathcal{R}(J)/\mathfrak{m}\mathcal{R}(J)$ of $\mathcal{R}(J)$, that is, the standard graded $k$-algebra $$\mathcal{F}(J) = \bigoplus_{n=0}^{\infty} J^n / \mathfrak{m} J^n=k\oplus J/\mathfrak{m}J\oplus J^{2}/\mathfrak{m}J^2\oplus \cdots.$$ We denote its Krull dimension by $\ell (J)$ (called the {\it analytic spread of $J$}).  Now we just want to point out that if $\mathcal{F}(J)$ is Cohen--Macaulay and $r_I(J)\geq s(J)-1$ (where $I$ is a minimal reduction of $J$), then the numerator of its Hilbert series has degree exactly $\mathfrak{d}_{3J}(I)$, provided that $J$ contains a regular element and $k$ is infinite. Precisely, by \cite[Theorem 2.1(2)]{DRV} and  Proposition \ref{propdaoalpha},  the Hilbert series of $\mathcal{F}(J)$ can be expressed as
$$H(\mathcal{F}(J), t) = \frac{1+\sum_{i=1}^{\mathfrak{d}_{3J}(I)} \lambda\left(J^i/(IJ^{i-1} + \mathfrak{m}J^i)\right) t^i}{(1-t)^{\ell(J)}}.$$ A situation where this holds is the one assumed in Proposition \ref{propbuchsbaum}, under the additional hypothesis that $\mathcal{F}(J)$ is Cohen--Macaulay.
\end{Remark}

\begin{Definition}\rm Maintain the setting and notations of Definitions \ref{a-inv} and \ref{defCMreg}. Given an integer $t\geq 0$, the \emph{Castelnuovo--Mumford regularity at and above level t} of the graded ring $S$ is defined as
$$\operatorname{reg}^t(S)\coloneq\operatorname{max}\{a_j(S)+j \mid j\ge t\}. $$
\end{Definition}

\smallskip

The next proposition uses the notion above, with $t$ taken as the analytic spread of a given regular ideal, to present a lower bound for the third Dao number (which, as we already know, equals the first Dao number).
 
\begin{Proposition} \label{propCMreg}
    Let $R$ be a local ring with infinite residue field. Let $J$ be an ideal of $R$ containing a nonzerodivisor and $I$  a minimal reduction of $J$. Then,
$$\operatorname{reg}^{\operatorname{\ell}(J)}\mathcal{G}(J) \le \mathfrak{d}_{3J}(I).$$

\end{Proposition}
\begin{proof} By \cite[Theorem 18.3.12]{BS}, we have $\operatorname{reg}^{\ell(J)}\mathcal{G}(J)\le r_{I}(J)$. On the other hand, by Proposition \ref{propdaoalpha} we can write $$r_{I}(J)\le \operatorname{max}\{r_{I}(J), s(J)-1\}=\mathfrak{d}_{3J}(I).$$\qed \end{proof}

\begin{Remark}
\rm When $J$ is an $\mathfrak{m}$-primary ideal, we have $\ell(J) = \dim(R)$, and so Proposition \ref{propCMreg} gives
$\operatorname{reg}^{\dim(R)} \mathcal{G}(J) \le \mathfrak{d}_{3J}(I)$. A natural question, for arbitrary $J$, is whether $\operatorname{reg}^{\ell(J)} \mathcal{G}(J) \le \mathfrak{d}_{2J}(I)$, but this is false; for an example, take $R=k[\![t^2, t^3]\!]$ (with $k$ an infinite field), $J={\mathfrak m}=\langle t^2, t^3\rangle$ and $I=\langle t^2\rangle$. Then, $I$ is a minimal reduction of $J$ and it can be shown that ${\mathcal G}(J)=k[X, Y]/\langle Y^2\rangle$, $\ell (J)=1$ and $$\operatorname{reg}^{1}\mathcal{G}(J)=1>0=\mathfrak{d}_{2J}(I),$$ despite the fact that $\mathfrak{d}_{3J}(I)=1$, which in turn illustrates that Proposition \ref{propCMreg} is sharp.

\end{Remark}

\subsection{The type of 1-dimensional Cohen--Macaulay rings} For a Cohen--Macaulay local ring $R$ possessing a canonical module $\omega_R$, we denote by $\tau(R)$ the (Cohen--Macaulay) type of $R$, which can be interpreted as the minimal number of generators of $\omega_R$. Now let $(R,\mathfrak m)$ be a 1-dimensional Cohen--Macaulay local ring which is not a valuation ring and whose total ring of fractions is Gorenstein (e.g., when $R$ is a domain), together with an irreducible $\mathfrak m$-primary ideal $J\subseteq \mathfrak m^2$. If $I$ is a minimal reduction of $J$ (note for completeness that, in this situation, $I$ must be a principal ideal), it is shown in \cite[Proposition 2.6]{GGHV} that
$$\lambda(J/I)\ge \tau(R)-1$$
and, in the case of equality, $r(J)\leq 2$. In this context, we have the following result.

\begin{Corollary} \label{Daocanonical} Let $(R,\mathfrak{m})$ be a non-regular 1-dimensional Cohen--Macaulay local ring with infinite residue field, possessing a canonical module. Suppose the  total ring of fractions of $R$ is Gorenstein. Let $J$ be an irreducible $\mathfrak{m}$-primary ideal with $J\subset \mathfrak{m}^{2}$. If $I$ is a minimal reduction of $J$ satisfying $\lambda(J/I)=\tau(R)-1$, then $$\mathfrak{d}_{3J}(I)\le 2.$$
\end{Corollary}

\begin{proof}
By Corollary \ref{onedimbuchsbaum}, we have $\mathfrak{d}_{3J}(I) = r_I(J)$ ($=r(J)$). Note that, in the present context, being non-regular implies that $R$ is not a valuation ring. Now we are in a position to apply \cite[Proposition 2.6]{GGHV} to obtain $r_I(J) \le 2$, thus yielding the result. \qed
\end{proof}

\begin{Example}\rm 
Let $k$ be an infinite field of characteristic 3 and $S=k[\![X,Y,Z]\!]$. Consider the ideal
$$L=\langle X^2-YZ,Y^2-XZ,Z^2-XY\rangle$$ and set $R=S/L$ with maximal ideal ${\mathfrak m}$. Let $x,y,z$ be
the images of $X,Y,Z$ in $R$.
By \cite[Example 4.8]{GGHV}, the ideal $C=\langle x,z\rangle $ is a canonical ideal of $R$, with a
minimal reduction $\langle x\rangle $. Let us first determine its reduction number.
Using the relations in $R$, we have
$C^2=\langle x^2,xz,z^2\rangle =
\langle x^2,xz,xy\rangle
=x\mathfrak m.$ Similarly,
$$C\mathfrak m
=\langle x,z\rangle \langle x,y,z\rangle
=\langle x^2,xy,xz,yz,z^2\rangle
=\langle x^2,xy,xz\rangle
=x\mathfrak m.$$
Therefore, $C^3=xC\mathfrak m
=x^2\mathfrak m=xC^2.$ On the other hand, $C^2\neq xC$.
Indeed, $xy\in C^2$, whereas
$xy\notin xC$; for if it were,
the regularity of $x$ would imply
$y\in C$, which is impossible
since $R/C\cong k[\![y]\!]/\langle y^2\rangle$.
We thus conclude that $r_{\langle x\rangle }(C)=2$.

Since $x$ is $R$-regular,
multiplication by $x$ induces an
isomorphism of $R$-modules $C\cong  xC.$     Consequently, $xC = \langle x^2, xz \rangle $ is also a canonical ideal of $R$. Since $\langle x \rangle$ is a reduction of $C$, we have $C^{n+1} = xC^n$
for all sufficiently large $n$. Multiplying by $x^{n+1}$,  $$(xC)^{n+1} = x^2(xC)^n \quad \mbox{for\, all} \quad n\gg 0,$$
and so the ideal $I := \langle x^2 \rangle $ is a reduction of $J:=xC$.
Since $R$ is a local ring of dimension $1$ and $J$ is $\mathfrak{m}$-primary, this reduction is minimal. Moreover, $J \subseteq \mathfrak{m}^2$. Note $C^2 \neq xC$ implies $J^2 = x^2C^2 \neq x^3C = IJ$.

In turn, the equality $C^3 = xC^2$
yields $J^3 = x^3C^3 = x^4C^2 = IJ^2$. Therefore, $I$ is a minimal reduction
of $J$ and $r_I(J) = 2$. To compute the length of $J/I$, we observe that $x$, being a nonzerodivisor, induces an isomorphism $$J/I = xC/x^2R \cong C/xR$$ of ideals of $R/\langle x \rangle$. Now, since $R/\langle x \rangle \cong
k[\![y, z]\!]/\langle y^2, yz, z^2 \rangle$, the module $C/xR=\langle x,z\rangle/\langle x\rangle$ corresponds to the ideal generated by the class of $z$ in this quotient. Such a class is non-zero and is annihilated by the maximal ideal. Therefore, $\lambda_R(C/xR)=1$
and hence $\lambda_R(J/I)=1$.

Since the (irreducible) canonical ideal $C$ has two
minimal generators, we have $\operatorname{type}(R)=2$.
Thus, $\lambda_R(J/I) =\operatorname{type}(R)-1=1$. Finally, because ${\rm char}(k)=3$, it can be shown that the total ring of fractions of $R$ is isomorphic to the Artinian ring $k(\!(x)\!)[U]/\langle U^3-1\rangle\cong k(\!(x)\!)[\epsilon]/\langle {\epsilon}^3\rangle$, which is clearly Gorenstein. Now, Corollary \ref{Daocanonical} (and its proof) gives $$\mathfrak{d}_{3J}(I)=r_I(J)=2.$$
\end{Example}

\subsection{Postulation number} If $(R, \M)$ is a local ring and $J$ is an $\M$-primary ideal of $R$, then the corresponding {\it Hilbert--Samuel function} is given by $$H_{J}(n) \, = \, \displaystyle{\lambda\left(R / J^{n}\right)}$$ for any integer $n \geq 1$, and $H_{J}(n) = 0$ if $n \leq 0$. The symbol $\lambda(-)$ denotes length of $R$-modules. It is well-known that $H_J(n)$ coincides with a polynomial $P_J(n)$ -- the {\it Hilbert-Samuel polynomial of $J$} -- for all $n\gg 0$.

\begin{Definition}\rm The \textit{postulation number} of $J$ is the integer
$$\rho(J) \, = \, \mathrm{inf}\{n \in \mathbb{Z} \mid H_{J}(t) = P_{J}(t) \, \, \text{for all $t\ge n$}\}.$$
\end{Definition}

Note this definition is the same adopted, e.g., in \cite{Elias}, but it is worth observing that many sources take $\rho(J)-1$ as the definition of postulation number (so, there is no unified convention about this).
Moreover, the functions $H_J(n)$ and $P_J(n)$ are defined for all integers $n$, so $\rho(J)$ can be  negative, as emphasized in \cite[Introduction, p.\,335]{Marley2}.

\begin{Proposition} \label{proppostnumb}
Let $(R, \mathfrak{m})$ be a Cohen--Macaulay local ring with infinite residue field and $\operatorname{depth}(R) > 0$. Let $J$ be an $\mathfrak{m}$-primary ideal, $w \in J \setminus \mathfrak{m}J$ a superficial element of $J$, and set $\chi_w(J) :=\max\left\{\rho(J), \rho(J/\langle w \rangle)\right\}$. Then 
$$\mathfrak{d}_{3J}(J) \le \operatorname{max}\{0,\min \left\{ \chi_w(J), \operatorname{reg} \mathcal{R}(J) \right\}\}.$$
\end{Proposition}

\begin{proof}
Since $\operatorname{depth}(R) > 0$ and $J$ is $\mathfrak{m}$-primary, we obtain that $J$ contains a regular element. As  $w \in J \setminus \mathfrak{m}J$ is a superficial element, we apply \cite[Proposition~1.3]{Elias} to write
$$J^{n+2} : w = J^{n+1} \quad \text{for\, all } \quad n \ge \chi_w(J).$$
Now, combining $\mathfrak{d}_{1J}(J)=\mathfrak{d}_{3J}(J)$ (see Proposition \ref{daoinequality}) with Proposition \ref{daoreg} yields 
the result. \qed
\end{proof}

\begin{Example}\rm  Consider the 2-dimensional regular local ring
$R = \mathbb{Q}[X, Y]_{\langle X, Y \rangle}$. Let $J = \langle X^{10}, X^8 Y, XY^4, Y^5 \rangle$, which is an $\mathfrak{m}$-primary ideal of $R$. By \cite[Example~2.4]{Elias}, the element $w=X^{10} + X^8 Y + XY^4 + Y^5$ is superficial for $J$, and satisfies
$$\chi_w(J)=2.$$ 
Moreover, by the proof of \cite[Corollary~5.4]{COLLECT}, we have $\operatorname{reg} \mathcal{R}(J) \ge \rho(J) = 2$. Now Proposition \ref{proppostnumb} gives $\mathfrak{d}_{3J}(J)\le 2$. 
Precisely, an independent calculation shows that ($\operatorname{reg}\mathcal{R}(J)=3$ and) $\mathfrak{d}_{3J}(J)=2$. Therefore, the bound established in Proposition \ref{proppostnumb} is attained in this case.
\end{Example}

\begin{Example}\rm
Let $k$ be an infinite field and $R=k[\![X,Y,Z]\!]/\langle Y^4-X^5\rangle$ with maximal ideal $\mathfrak m=\langle X,Y,Z \rangle R$. Note that the image $z\in \mathfrak{m}\setminus \mathfrak{m}^{2}$ of $Z$ in $R$  is a superficial element. We have $\mathcal{G}(\mathfrak{m})\cong k[X,Y,Z]/\langle Y^{4}\rangle$, which is Cohen--Macaulay. Therefore, \cite[Remark 1.6]{Rossi-Swanson} gives $s(\mathfrak{m})=1$, and by Proposition \ref{propdaoalpha} it follows that $$\mathfrak{d}_{3\mathfrak{m}}(\mathfrak{m})=s(\mathfrak{m})-1=0.$$ We also have
$\rho(\mathfrak{m})=2$, $\rho(\mathfrak m/\langle z\rangle)=3$, and
$\operatorname{reg}\mathcal{R}(\mathfrak m)=3.$
This shows that the bound in Proposition \ref{proppostnumb} can be strict.    
\end{Example}

\subsection{Ideals locally of linear type in certain codimension}

Recall that, given a local ring $(S, {\mathfrak n})$, an ideal $L$ of $S$ is  said to be {\it of linear type} if the natural epimorphism from the symmetric algebra ${\rm Sym}_S(L)$ onto the Rees algebra $\mathcal{R}(L)$ is an isomorphism.

\begin{Proposition} \label{eqcmring}
   Let $(R, \mathfrak{m}, k)$ be a $d$-dimensional Cohen--Macaulay local ring with $k$ infinite, and let $J$ be an ideal of $R$ which can be generated by $\nu$ elements, with $2\leq \nu\leq {\rm min}\{d,\, \operatorname{height}(J)+1\}$. Assume that the localization $J_{P}$ is of linear type for every prime ideal $P\supset J$ satisfying $\operatorname{{height}}(P)=\operatorname{{height}}(J)$. Then, for any minimal reduction $I$ of $J$,
$$\mathfrak{d}_{3J}(I)=0.$$
\end{Proposition}
\begin{proof} First, because $R$ is Cohen--Macaulay,  $\operatorname{height}(J)+1\geq 2$ implies ${\rm grade}(J)={\rm height}(J)\geq 1$, so $J$ contains a nonzerodivisor. In addition, $R$ is unmixed and must satisfy Serre's condition $S_{\nu}$. Now, by \cite[Lemma 2.2(a)]{Char} we have $\operatorname{reg}\mathcal{R}(J)=0$. Hence, Proposition \ref{daoreg}  yields $\mathfrak{d}_{3J}(I)=0$ for every minimal reduction $I$ of $J$. \qed 
\end{proof}

\section{A question about Dao numbers, and applications}

This section has multiple purposes and relies upon a question concerning Dao numbers, which we are able to answer in a number of situations. In doing so, we establish connections to several important topics, such as reduction numbers,  Ratliff--Rush closure, Hilbert coefficients, and ideals generated by sequences of regular type.

\subsection{Statement of the problem and first confirmed cases}

If $(R, \M)$ is a 1-dimensional Cohen--Macaulay local ring with infinite residue field, then, according to \cite[Corollary 3.7]{CD}, there is an equality
$$\mathfrak{d}_{3\mathfrak{m}}(I) = {r}(\M)$$ for any minimal reduction $I$ of $\M$. Motivated by this result, \cite[Conjecture 3.8]{CD} predicts that, if now $(R, \mathfrak{m})$ is a Cohen--Macaulay local ring with infinite residue field and $\operatorname{dim}(R)\ge 2$,   and if $I$ is a minimal reduction of $\mathfrak{m}$, then $\mathfrak{d}_{3\mathfrak{m}}(I)=r_{I}(\mathfrak{m)}$. Some partial affirmative solutions can be found in \cite{ACD, CD}.

While this conjecture remains open in its original form, we might be tempted to propose and tackle a natural generalization of it by replacing $\M$ with an $\mathfrak{m}$-primary ideal $J$. However, as we will show, counterexamples exist in this context, paving the way for fruitful discussions, based on Proposition \ref{propdaoalpha} and consequently regarding the relations between  $r_I(J)$ and $s(J)-1$, in particular whether $s(J)-1>r_I(J)$ is possible (in this situation, we would have $\mathfrak{d}_{3J}(I)>r_I(J)$). We begin providing illustrations of the latter phenomenon. Such examples also provide a negative answer to \cite[Question 3.14]{COLLECT}.

\begin{Example}\rm \label{Lascou1} In the 2-dimensional regular local ring  ${\mathbb Q}[\![X, Y]\!]$, the ${\mathfrak m}$-primary ideal $J=\langle X^{10}, X^9Y, X^4Y^6, X^3Y^7, X^2Y^8, Y^{10}\rangle$ has $I=\langle X^{10}, X^9Y+Y^{10}\rangle$ as a minimal reduction and satisfies $r_I(J)=2<4=s(J)-1$, so that $\mathfrak{d}_{3J}(I)=4$ by Proposition \ref{propdaoalpha}. Now, consider the ideal $L:=J+\langle X^5Y^5\rangle$. Then, the same $I$ is also a minimal reduction of $L$ and in this case it can be shown that $r_I(L)=2<3=s(L)-1$; hence, $\mathfrak{d}_{3L}(I)=3$ by Proposition \ref{propdaoalpha}.
    
\end{Example}

\begin{Example}\rm \label{Lascou2} The above behavior is not peculiar to the 2-dimensional case. Indeed, in the 3-dimensional regular local ring  ${\mathbb Q}[\![X, Y, Z]\!]$, the ${\mathfrak m}$-primary ideal $$J=\langle X^{9}, X^7Y^2, XY^8, Y^{9}\rangle + Z{\mathfrak m}^8$$ has $I=\langle X^9+XY^{8}, Y^9, Z^9\rangle$ as a minimal reduction and satisfies $r_I(J)=4<5=s(J)-1$, so that $\mathfrak{d}_{3J}(I)=5$ by Proposition \ref{propdaoalpha}.

\end{Example}

So it seems natural  to raise the following question, motivated in essence 
by \cite[Corollary 3.7]{CD} as well as by several explicit computations. Most of the results to be presented throughout this section are confirmations in particular situations.

\begin{Question}\label{general}\rm
Let $(R,\mathfrak{m})$ be a Cohen--Macaulay local ring with positive dimension and infinite residue field. Let $J$ be an $\M$-primary ideal which is not a parameter ideal, and $I$ be a minimal reduction of $J$. When does the equality $$\mathfrak{d}_{3J}(I)=r_{I}(J)$$ hold? Note that, by Proposition \ref{propdaoalpha}, this is equivalent to $r_{I}(J)\geq s(J)-1$. 
\end{Question}

It is worth mentioning that if $J$ is a parameter ideal then the problem becomes easy as in this case $\mathfrak{d}_{3J}(I)=r_{I}(J)=0$ (the vanishing of the reduction number is  well-known, while, for the equality $\mathfrak{d}_{3J}(I)=0$, notice that $\operatorname{reg}\mathcal{R}(J)=0$ and apply Proposition \ref{daoreg}).

\begin{Remark} \label{casesconjecture}\rm We first record that the equality proposed in Question \ref{general} holds in the following  situations:

\begin{enumerate}
    \item[(1)] $\operatorname{depth}(\mathcal{G}(J)) \ge 1$ (in this case, $s(J)=1$ by \cite[Remark 1.6]{Rossi-Swanson} and we apply Proposition \ref{propdaoalpha}) or  $\operatorname{depth}(\mathcal{G}(J)) \ge \operatorname{dim}(R) - 1$. Evidently, the latter condition is the strongest when ${\rm dim}(R)\geq 2$ and follows from Proposition \ref{propbuchsbaum}; notice that, in particular, this yields an automatic solution to Question \ref{general} in the 1-dimensional case, thus also providing a generalization of \cite[Corollary 3.7]{CD} for $\M$-primary ideals.

    \item[(2)] \textit{$\ell(J)=1$}. Indeed, by  \cite[Proposition 4.2]{Rossi-Swanson}, when $J$ admits a principal minimal reduction (such as in the 1-dimensional case, for instance), we have $s(J) \le {\rm max}\{1, r(J)\}$ and then Proposition \ref{propdaoalpha} gives $\mathfrak{d}_{3J}(I) = r_I(J)$. Note this also gives an alternative way to settle the 1-dimensional case of our problem. 
\end{enumerate}
\end{Remark}

\begin{Proposition}
The equality proposed in Question \ref{general} holds if $s(J) = 4$ and $J$ is integrally closed.    
\end{Proposition}
\begin{proof} Suppose, by way of contradiction, that $s(J)-1>r_{I}(J)$. Then, $r_{I}(J)\le 2$. Since $J$ is an $\mathfrak{m}$-primary integrally closed ideal and $IJ^2 = J^3$, it follows from \cite[Theorem 3.6]{CORSO} that the ring $\mathcal{G}(J)$ is Cohen--Macaulay. Now, \cite[Remark 1.6]{Rossi-Swanson} yields $s(J)=1$, a contradiction. Thus $s(J)-1\leq r_{I}(J)$, which by Proposition \ref{propdaoalpha} guarantees the result.  \qed
\end{proof}

\medskip

Our next result extends \cite[Theorem 4.5]{ACD} to the context of Question \ref{general}.

\begin{Proposition} \label{propgenACD}
The equality proposed in Question \ref{general} holds if $s(J) \ge 3$ and $I \widetilde{J^{s(J)-2}} = IJ^{s(J)-2}$.
\end{Proposition}
\begin{proof} We first claim that $r_I(J) \ge s(J)-1$.
Suppose the contrary, i.e., $r_I(J) \le s(J)-2$. Since $I$ is a minimal reduction of $J$, we can apply \cite[Proposition 4.2]{Rossi-Swanson} if $d = 1$, \cite[Proposition 2.4]{Mafi} if $d=2$, and \cite[Theorem 2.10]{Mafi} if $d \ge 3$ (note that, in this case, $I$ can be generated by a tame superficial sequence by \cite[Lemma 2.7]{Mafi}), in order to deduce that $I \widetilde{J^n} = \widetilde{J^{n+1}}$ for every $n \ge r_I (J)$. In particular, taking $n = s(J)-2$, 
$$\widetilde{J^{s(J)-1}} = I \widetilde{J^{s(J)-2}} = IJ^{s(J)-2} = J^{s(J)-1},$$
which contradicts the definition of $s(J)$. Hence $r_I(J) \ge s(J)-1$, as claimed. Finally, we use Proposition \ref{propdaoalpha}. \qed
\end{proof}

\begin{Corollary} \label{corrrgenconj}  The equality proposed in Question \ref{general} holds if $r_I(J)\leq 1$ or $s(J) = 3$.
\end{Corollary}
\begin{proof} First let us consider the situation where $r_I(J)\leq 1$. Set $d:={\rm dim}(R)>0$. Since $R/\mathfrak{m}$ is infinite and $I$ is a minimal reduction of $J$, we have $\mu (I)=\ell(J)$, which agrees with $d$ because $J$ is $\mathfrak{m}$-primary. So,
we can write $I=\langle x_1, \ldots, x_d \rangle$, with $x_1, \ldots, x_d$ an $R$-sequence and $IJ=J^2$. By \cite[Proposition 3.1]{Valava}, the corresponding initial forms $x_1^*, \ldots, x_d^*$ constitute a ${\mathcal G}(J)$-sequence, thus yielding that ${\mathcal G}(J)$ is Cohen--Macaulay.
Now apply Remark \ref{casesconjecture}(1). 

Next, assume  $s(J)=3$. If $r_I(J)\leq 1$
then, as shown in the previous case, ${\mathcal G}(J)$ is Cohen--Macaulay and again Remark \ref{casesconjecture}(1) yields $s(J)=1$, a contradiction. So, necessarily, $r_I(J)\geq 2$. Finally, Proposition \ref{propdaoalpha} guarantees that $\mathfrak{d}_{3J}(I)=\operatorname{max}\{r_{I}(J), 2\}=r_I(J)$, as needed.\qed
\end{proof}

\begin{Remark}\rm The case $r_I(J)\leq 1$ of the corollary above applies to the well-studied class of {\it generalized Ulrich ideals}, i.e., $\mathfrak{m}$-primary ideals $J$ (of the same local ring $R$ as above) with $J/J^2$ free as an $R/J$-module and having a parameter ideal $I$ as a reduction with $r_I(J)\leq 1$ (see \cite[Section 6]{COLLECT} and the related references given there).
    
\end{Remark}

Recall the well-known fact that, for a $d$-dimensional local ring $(R, \M)$, the Hilbert polynomial of an $\M$-primary ideal $J$ can be uniquely written in the form $$P_J(n)=\sum_{i=0}^{d}(-1)^i e_i(J)\binom{n+d-i-1}{d-i}.$$

\begin{Definition}\label{hcoeff}\rm The integers
$e_0(J),e_1(J),\ldots,e_d(J)$
are called {\it Hilbert coefficients} of $J$. The number $e_0(J)$ is the {\it multiplicity} of $J$.
\end{Definition}

We now record the following consequence of Corollary \ref{corrrgenconj}. 

\begin{Corollary}
\label{GeneralizaparaJ} The equality proposed in Question \ref{general} holds if ${\rm dim}(R)=2$, $J$ is integrally closed and
$e_{2}(J)=e_{1}(J)-e_{0}(J)+\lambda(R/J)=3.$ Moreover, in this case the reduction number $r(J)$ is independent {\rm (}see Definition \ref{rednumb}{\rm )}. \end{Corollary}
\begin{proof}
Since $J$ is an $\mathfrak{m}$-primary integrally closed ideal and $e_{2}(J)=e_{1}(J)-e_{0}(J)+\lambda(R/J)$, then  \cite[Lemma 3.3]{PRISAH} gives that $\operatorname{depth}(\mathcal{G}(J))$ is either 0 or 2.  If $\operatorname{depth}(\mathcal{G}(J))=2$, then $\mathcal{G}(J)$ is Cohen--Macaulay and the result follows from Remark \ref{casesconjecture}(1). So we may assume $\operatorname{depth}(\mathcal{G}(J))=0$. As $J$ is integrally closed, we must have $I \cap \overline{J^2} = IJ$ by \cite[Remark 4.2]{OZE}. Thus,
$$IJ\subseteq I\cap J^{2}\subseteq I\cap \overline{J^{2}}=IJ,$$
whence $I \cap J^2 = IJ$, which according to \cite[Corollary 2.10]{OZE} forces 
$$e_{1}(J)\ge e_{0}(J)-\lambda(R/J)+\lambda(J^{2}/IJ).$$ The hypothesis $e_{1}(J)-e_{0}(J)+\lambda(R/J)=3$ implies $\lambda(J^{2}/IJ)\le 3$. We now examine each of the possibilities:
\begin{itemize}
\item  If $\lambda(J^{2}/IJ)=0$, then $J^{2}=IJ$, and consequently $J^{n+1}=IJ^{n}$ for $n\ge 1$. This implies $J^{n+1}\subseteq I$ and so
$$I\cap J^{n+1}=J^{n+1}=IJ^{n}. $$
For $n=0$, the condition $I\cap J=I$ holds trivially; thus, the conditions of \cite[Corollary 2.7]{Valava} are satisfied, which guarantees that $\mathcal{G}(J)$ is Cohen--Macaulay -- a contradiction, since $\operatorname{depth}(\mathcal{G}(J))=0$.

\item  If $\lambda(J^{2}/IJ)=1$, then by \cite[Proposition 2.3]{Ghe} we have $\operatorname{depth}(\mathcal{G}(J))\ge 1$, which is again a contradiction.

\item  If $\lambda(J^{2}/IJ)=3$, then we have
$$e_{1}(J)=e_{0}(J)-\lambda(R/J)+3=e_{0}(J)-\lambda(R/J)+\lambda(J^{2}/IJ).$$
Using again \cite[Corollary 2.10]{OZE}, we obtain that $\mathcal{G}(J)$ is Cohen--Macaulay, a contradiction.
\end{itemize}

It follows that, necessarily, $\lambda(J^{2}/IJ)=2$. Therefore, we can write $e_{1}(J)=e_{0}(J)-\lambda(R/J)+3=e_{0}(J)-\lambda(R/J)+\lambda(J^{2}/IJ)+1$. 
Now \cite [proof of Theorem 4.3]{OZE} ensures that $s(J)=3$ and then the desired result follows from Corollary \ref{corrrgenconj}. \qed \end{proof}

\begin{Example}\rm 
 Consider the 2-dimensional  local ring $R={\mathbb Q}[\![X,Y,Z]\!]/\langle X^{3}+Y^{5}+Z^{5}\rangle$ and let $x,y,z$ denote the images of $X,Y,Z$ in $R$. Consider the integrally closed ideal
 $$J=\overline{\langle x^2, y^4\rangle}=\langle x^{2}, xz^{2}, xyz, xy^{2}, z^{4}, yz^{3}, y^{2}z^{2}, y^{3}z, y^{4} \rangle.$$
 According to \cite[Example 3.4 (ii)]{PRISAH}, we have $$e_{0}(J)=40, ~ e_{1}(J)=30, ~  e_{2}(J)=3 ~~ {\rm and} ~~ \lambda (R/J)=13,$$ and so Corollary \ref{GeneralizaparaJ} implies $\mathfrak{d}_{3J}(I)=r_{I}(J)=r(J)$ for every minimal reduction $I$ of $J$.  Now let us determine this common value. Set $I=\langle x^2, y^4\rangle$. Since $J=\overline{I}$ is integral over $I$, the ideal $I$ must be a reduction of $J$; furthermore, from $\mu(I)=2=\ell(J)$ (where, as usual, $\mu(-)$ denotes minimal number of generators of modules over a given local ring) it follows that $I$ is a minimal reduction. 
By \cite[Example 3.4 (ii)]{PRISAH}, the Hilbert series of $\mathcal{G}(J)$ is
$$H(\mathcal{G}(J), t)=\dfrac{13+24t+3t^{2}}{(1-t)^{2}}, $$
and in addition $\operatorname{depth}(\mathcal{G}(J))=2$, which on the other hand yields
$$H(\mathcal{G}(J), t)=\dfrac{\lambda(R/J)+\displaystyle{\sum}_{n=1}^{r(J)}[\lambda(J^{n}/IJ^{n-1})-\lambda(J^{n+1}/IJ^{n})]t^{n} }{(1-t)^{2}}$$  by \cite[Proposition 2.3]{CorsoPinto}. Setting $a_{n}:=\lambda(J^{n}/IJ^{n-1})$ for $n\ge 1$ and comparing  numerators, we obtain ($a_1-a_2=24$ and)
$$\begin{cases}
a_2-a_3=3,\\
a_3-a_4=0,\\
a_4-a_5=0,\\
\hspace{0.15in} \hdots \end{cases} $$ In particular, we derive that $a_j=a_{j+1}$ for all $j\geq 3$. We claim $r_I(J)=2$. First note $r_I(J)\geq 1$ as the inclusion $I\subset J$ is strict. Suppose by way of contradiction that either $r_I(J)=1$ or $r_I(J)\geq 3$. In the former case, $J^2=IJ$ and so $a_2=0$, which gives $a_3=-3<0$, an absurd. Now if $r:=r_I(J)\geq 3$ then $a_r=a_{r+2}$, which yields a contradiction since, by the definition of reduction, $a_r\neq 0$ while $a_{r+2}=0$. Hence $r=2$, and we finally obtain
$$\mathfrak{d}_{3J}(I)=2.$$
\end{Example}

\subsection{The second Hilbert coefficient}

Let $(R,\mathfrak m)$ be a Cohen--Macaulay local ring of dimension $d>0$, and let $J$ be an $\mathfrak m$-primary integrally closed  ideal. It is known that $e_2(J) \ge \lambda(J^2/IJ)$ whenever $I$ is a minimal reduction of $J$ (see \cite[Theorem 3.6]{CORSO}). In the two propositions below, we explore the cases $e_2(J) = \lambda(J^2/IJ)$ and $e_2(J) = \lambda(J^2/IJ) +1$.

\begin{Proposition}\label{Daoe2} The equality proposed in Question \ref{general} holds if $\operatorname{dim}(R)\ge 2$, $J$ is integrally closed, and  $e_2(J) = \lambda(J^2/IJ)$. Moreover, in this case, $$\mathfrak{d}_{3J}(I) = \operatorname{reg} \mathcal{R}(J) \le 2.$$
\end{Proposition}

\begin{proof}
 If $e_2(J) = \lambda(J^2/IJ)$, then \cite[Theorem 3.6(b)]{CORSO} yields $J^3 = IJ^2$ for any minimal reduction $I$ of $J$, so that $r_I(J) \le 2$. The same theorem guarantees that $\mathcal{G}(J)$ is Cohen--Macaulay. By Proposition \ref{propbuchsbaum}, we get  $\mathfrak{d}_{3J}(I)=r_I(J)=\operatorname{reg} \mathcal{R}(J)$. \qed
\end{proof}

\begin{Proposition}\label{dao=3} The equality proposed in Question \ref{general} holds if $\operatorname{dim}(R)\ge 2$, $J$ is integrally closed, and  $e_2(J) = \lambda(J^2/IJ) + 1$. Moreover, in this case,  $$\mathfrak{d}_{3J}(I)=3.$$
\end{Proposition}
\begin{proof} First, as shown in the proof of Corollary \ref{GeneralizaparaJ} (using that $J$ is integrally closed), we have $I\cap J^2=IJ$. Now, by  \cite[Theorem 12]{Itoh} and \cite[Corollary 2.10]{OZE},  
$$\lambda(J^{2}/IJ)\le e_{1}(J)-e_{0}(J)+\lambda(R/J)\le e_{2}(J)=\lambda(J^{2}/IJ)+1.$$ Again by \cite[Corollary 2.10]{OZE}, the validity of the equality $\lambda(J^{2}/IJ)=e_{1}(J)-e_{0}(J)+\lambda(R/J)$ is equivalent to $J^{3}=IJ^{2}$ and in this case $e_{2}(J)=e_{1}(J)-e_{0}(J)+\lambda(R/J)=\lambda(J^{2}/IJ)$, a contradiction. Therefore, the first Hilbert coefficient can be expressed as $$e_{1}(J)=e_{0}(J)-\lambda(R/J)+\lambda(J^{2}/IJ)+1.$$ By \cite[Theorem 1.2]{OZE}, we have $J^{4}=IJ^{3}$ and, as we have already seen that necessarily $J^{3}\neq IJ^{2}$, we conclude $r_{I}(J)=3$. Now set $c:=\lambda(J^{3}/IJ^{2})$. By \cite[Theorem 1.2]{OZE} we must have $1\le c\le d$, where $d:=\operatorname{dim}(R)$. If $c=1<d$ then from \cite[Theorem 1.2(iii)]{OZE} it follows that $e_{2}(J)=e_{1}(J)-e_{0}(J)+\lambda(R/J)+1=\lambda(J^{2}/IJ)+2$, a contradiction. Thus, two cases remain to be analyzed:
\begin{itemize}
\item If $c=d$ then by \cite[Theorem 1.2(v)]{OZE} we have $e_{i}(J)=0$ for $3\le i\le d$. Together with the equalities $e_{2}(J)=\lambda(J^{2}/IJ)+1$ and $e_{1}(J)=e_{0}(J)-\lambda(R/J)+\lambda(J^{2}/IJ)+1$, this allows us to apply \cite[proof of Theorem 4.3]{OZE} in order to get $s(J)=3$. By Corollary \ref{corrrgenconj}, we obtain $\mathfrak{d}_{3J}(I)=r_{I}(J)=3$.

\item If $2\le c<d$ then by \cite[Theorem 1.2(i)]{OZE} we obtain $\operatorname{depth}(\mathcal{G}(J))\ge d-c\ge 1$. Using Remark \ref{casesconjecture}(1), we can write $\mathfrak{d}_{3J}(I)=r_{I}(J)=3$. \qed
\end{itemize}  \end{proof}

\begin{Example}\rm Let $k$ be an infinite field and consider 
$$R=k[\![X,Y,U,V,W]\!]/\langle W^{2}, WU, WV, UV, YW-U^{3}, XW-V^{3} \rangle,$$ which is a 2-dimensional Cohen--Macaulay local ring. Let $x, y, u, v, w$ denote the images in $R$ of $X, Y, U, V, W$. Consider the ideals $\mathfrak{m}=\langle x,y,u,v,w\rangle R$ and $I=\langle x,y\rangle R$. We claim that $I$ is a minimal reduction of $\mathfrak{m}$. Indeed, first notice that
$$\mathfrak{m}^{2}= I\mathfrak{m}+\langle u^{2},v^{2}\rangle.$$
Consequently, using also that $u^2I+v^2I\subseteq I\mathfrak{m}^2$, we have
$$\mathfrak{m}^{3}
  = I\mathfrak{m}^{2}+\mathfrak{m}\langle u^{2},v^{2}\rangle=
   I\mathfrak{m}^{2}+u^{2}\langle x,y,v, w\rangle
     +v^{2}\langle x,y,u, w\rangle+\langle u^{3},v^{3}\rangle =$$
  $$I\mathfrak{m}^{2}+u^{2}I+v^{2}I
     +\langle u^{3},v^{3}\rangle = I\mathfrak{m}^{2}+\langle u^{3},v^{3}\rangle = I\mathfrak{m}^{2}+\langle yw,xw\rangle = I\mathfrak{m}^{2}+Iw.$$ Thus we can write
$$\mathfrak{m}^{4}= I\mathfrak{m}^{3}+I(w\mathfrak{m})
  = I\mathfrak{m}^{3}+I\langle yw,xw\rangle
  = I\mathfrak{m}^{3}+I\langle u^{3},v^{3}\rangle = I\mathfrak{m}^{3}.$$
Since $\mu(I)=2=\operatorname{dim}(R)$,  the reduction $I$ is  minimal. By \cite[Example 3.4(i)]{PRISAH}, the Hilbert series of the associated graded ring of $\mathfrak{m}$ is
$$H(\mathcal{G}(\mathfrak{m}),t)=\dfrac{1+3t+3t^{3}-t^{4}}{(1-t)^{2}},$$ which allows us to derive $e_{0}(\mathfrak{m})=6$ and
$e_{2}(\mathfrak{m} )=3$. By \cite[Theorem 1.2]{OZE} we have $$\lambda(\mathfrak{m}^{2}/I\mathfrak{m})=e_{0}(\mathfrak{m})+\lambda(R/\mathfrak{m})-\lambda(\mathfrak{m}/\mathfrak{m}^{2})=6+1-5=2$$ and so $e_{2}(\mathfrak{m})=3=\lambda(\mathfrak{m}^{2}/I\mathfrak{m})+1$. Now Proposition \ref{dao=3} gives $\mathfrak{d}_{3\mathfrak{m}}(I)=3$.    
\end{Example}

\subsection{Ideals generated by sequences of regular type} The central notion in this part, recalled below, was introduced in \cite{Trung}.

\begin{Definition}
\rm Given an integer $t\geq 0$, a sequence $x_1, \ldots, x_k$ of $k\geq 2$ elements of a ring is called a {\it sequence of regular type $t$} if, setting $J = \langle x_1, \ldots, x_k \rangle$, we have
$$(\langle x_1, \ldots, x_i \rangle : x_{i+1}) \cap J^{t+1} = \langle x_1, \ldots, x_i \rangle J^t \quad \text{for\, all } \quad i = 0, \ldots, k-1,$$
and $t$ is the smallest non-negative integer satisfying this property. For instance, $d$-sequences (e.g., regular sequences) are of regular type 0; see \cite{Trung}.
\end{Definition}

\begin{Proposition}\label{Daotype} The equality proposed in Question \ref{general} holds in the following cases {\rm (}for convenience, set $r:=r_I(J)${\rm )}.
\begin{enumerate}
    \item[\rm (a)] $\operatorname{dim}(R)\leq  2$, $J$ is generated by a sequence of regular type $t$, and $\widetilde{J^r} = J^r$.
\item[\rm (b)] $\operatorname{dim}(R)\geq  3$, $J$ is generated by a sequence of regular type $t$,  $\widetilde{J^r} = J^r$, and $e_3(J) = e_2(J)(e_2(J) - 1)$.
\end{enumerate}
Moreover, in either case,  $$\mathfrak{d}_{3J}(I)=\operatorname{reg} \mathcal{R}(J) = t.$$
\end{Proposition}
\begin{proof}
First, since $J$ is generated by a sequence of regular type $t$,  \cite[Theorem 5.1]{Trung} implies $\operatorname{reg} \mathcal{R}(J) = \operatorname{reg} \mathcal{G}(J) = t$. Set $d:={\rm dim}(R)$.

\begin{enumerate}
    \item[\rm (a)] Let $d\leq 2$. If $d = 1$, Corollary \ref{onedimbuchsbaum} yields $\mathfrak{d}_{3J}(I)=r_{I}(J)=\operatorname{reg} \mathcal{R}(J)$. If $d = 2$, applying \cite[Proposition 2.6]{Mafi} together with Proposition \ref{propdaoalpha} and Proposition \ref{daoreg}, we obtain $\mathfrak{d}_{3J}(I) = r_{I}(J)=\operatorname{reg} \mathcal{R}(J) = t$.
    
    \item[\rm (b)] Let $d\geq 3$. By \cite[Theorem 5.8]{SY}, combined with Proposition \ref{propdaoalpha} and Proposition \ref{daoreg}, it follows that $\mathfrak{d}_{3J}(I) = r_{I}(J)=\operatorname{reg} \mathcal{R}(J)$. \qed
\end{enumerate}
\end{proof}

\subsection{Associated graded ring of the square} In this part we have the following result, related to the ring $\mathcal{G}(J^2)$.

\begin{Proposition} The equality proposed in Question \ref{general} holds if ${\rm dim}(R)=2$ and $\operatorname{depth}(\mathcal{G}(J^2))>0$.
\end{Proposition}

\begin{proof}
Suppose, by way of contradiction, that $\mathfrak{d}_{3J}(I) \neq r_I(J)$. By Proposition \ref{propdaoalpha}, this implies $r_I(J) < s(J) - 1$. Using \cite[Theorem 2.4]{Rossi-Dinh-Trung}, we can write 
$$\min \{ n \ge r_I(J) \mid \widetilde{J^n} = J^n \} = \max \{ r_I(J), s(J) \}=s(J),$$
which forces $\widetilde{J^{r_I(J)}} \neq J^{r_I(J)}$. Since $\operatorname{depth}(\mathcal{G}(J^2)) > 0$, \cite[Proposition 3.15]{MPRI} implies 
$s(J) \le r_I(J) + 1 <  s(J)$, a contradiction. \qed
\end{proof}

\section{Another sharp upper bound, and the Rees property} 

This section  is divided into two parts. The first one gives a sharp bound involving Castelnuovo--Mumford regularity of the Rees algebra and multiplicity. The second subsection investigates curious connections to the Rees property of certain product ideals; in fact, we shall derive a description of Dao numbers in terms of this property.

\subsection{A sharp upper bound} Our result is as follows.

\begin{Proposition} \label{propchar0}
 Let $(R, \mathfrak{m})$ be a Cohen--Macaulay local ring with $\operatorname{dim}(R)>0$ and whose residue field has characteristic zero. Let $J$ be an $\mathfrak{m}$-primary ideal and $I$ a minimal reduction of $J$ with $r_{I}(J)=r(J)$. If $\mathcal{G}(J)$ has no embedded primes, then $$\mathfrak{d}_{3J}(I) \le \operatorname{min}\{\operatorname{reg} \mathcal{R}(J), e_0(J)-1\}.$$
\end{Proposition}

\begin{proof} We have $\operatorname{dim}(\mathcal{G}(J))=\operatorname{dim}(R)>0$ and $\operatorname{Min}(\mathcal{G}(J))= \operatorname{Ass}(\mathcal{G}(J))$. We claim that the irrelevant ideal $\mathcal{G}(J)_+$ of $\mathcal{G}(J)$ has positive grade, i.e., it contains a nonzerodivisor. Suppose, by way of contradiction, the contrary. Then $\mathcal{G}(J)_+\subset \mathfrak{P}$ for some $\mathfrak{P} \in \operatorname{Min}(\mathcal{G}(J))$.
So, there is a surjection $\mathcal{G}(J)/\mathcal{G}(J)_+\rightarrow \mathcal{G}(J)/\mathfrak{P}$, which gives
$${\rm dim}(\mathcal{G}(J)/\mathfrak{P})\leq {\rm dim}(\mathcal{G}(J)/\mathcal{G}(J)_+)={\rm dim}(R/J)=0.$$ This forces $\mathfrak{P}=\mathfrak{M}$, where $\mathfrak{M}=\M\mathcal{G}(J)+\mathcal{G}(J)_+$ is
the homogeneous maximal ideal of $\mathcal{G}(J)$. Thus, $\mathcal{M}\in \operatorname{Min}(\mathcal{G}(J))$, which implies $\operatorname{dim}(\mathcal{G}(J))=0$, a contradiction. This shows that $\operatorname{depth}(\mathcal{G}(J)) \ge 1$. Now, \cite[Remark 1.6]{Rossi-Swanson} gives  $s(J)=1$. By Proposition \ref{propdaoalpha}, we have $r_I(J)=r(J)=\mathfrak{d}_{3J}(I)$. Since ${\rm char}(R/\mathfrak{m})=0$ and $\mathcal{G}(J)$ has no embedded primes, \cite[Proposition 1.142]{VASC} yields $r(J) \le e_0(J)-1$. Finally, Proposition \ref{daoreg} implies $\mathfrak{d}_{3J}(I) \le \operatorname{reg} \mathcal{R}(J)$, which completes the proof. \qed
\end{proof}
\medskip

\begin{Example}\rm
Consider $R=\mathbb{Q}[\![t^{4}, t^{5}]\!]$ and the ideal $I=\langle t^{4}\rangle \subset \mathfrak{m}=\langle t^{4}, t^{5} \rangle$. Routine calculations give $\mathfrak{m}^{2}=\langle t^{8}, t^{9}, t^{10}\rangle, $
$\mathfrak{m}^{3}=\langle t^{12}, t^{13}, t^{14}, t^{15}\rangle, $ and
$$\mathfrak{m}^{4}=\langle t^{16}, t^{17}, t^{18}, t^{19}, t^{20}\rangle=I\mathfrak{m}^{3}. $$ 
Since $\mathfrak{m}^{3}\neq I\mathfrak{m}^{2}$, we have $r_{I}(\mathfrak{m})=3$. From $\ell(\mathfrak{m})=\operatorname{dim}(R)=1=\mu(I)$ it follows that $I$ is a minimal reduction of $\mathfrak{m}$. Note $R\cong\mathbb Q[\![X,Y]\!]/\langle Y^4-X^5\rangle$, and according to \cite[Section 3.3]{GKP} we have $\mathcal{G}(\mathfrak{m})\cong \mathbb{Q}[X,Y]/\langle Y^{4}\rangle$ and so $\mathcal{G}(\mathfrak m)$ is Cohen--Macaulay. In particular, $\mathcal{G}(\mathfrak m)$ has no embedded primes, and by \cite[Theorem 3.5]{Rossi-Dinh-Trung} we have $$r_{I}(\mathfrak{m})=r(\mathfrak{m})=\operatorname{reg}\mathcal{R}(\mathfrak{m})=\operatorname{reg}\mathcal{G}(\mathfrak{m})=3,$$ which, by Proposition \ref{propdaoalpha}, yields $\mathfrak{d}_{3\mathfrak{m}}(I)=r_{I}(\mathfrak{m})=3$.  Because ${\rm dim}(R)=1$ and $I$ is a principal ideal generated by a regular element, we can write $e_{0}(\mathfrak{m})=e_{0}(I)=\lambda(R/I)$. Moreover, $R/\langle t^{4} \rangle \cong Q[\![X,Y]\!]/\langle X, Y^{4} \rangle \cong Q[\![Y]\!]/\langle Y^{4} \rangle$; therefore, $e_{0}(I)=\lambda(R/I)=\operatorname{dim}_{\mathbb{Q}}(Q[\![Y]\!]/\langle Y^{4} \rangle)=4$. This confirms that
$$3=\mathfrak{d}_{3\mathfrak{m}}(I)\le \operatorname{min}\{\operatorname{reg}\mathcal R(\mathfrak{m}), e_{0}(\mathfrak{m})-1\}=3,$$ i.e., the bound in Proposition \ref{propchar0} is attained.    
\end{Example}

\subsection{The Rees property} The following classical notion plays a key role in this part. As before, and as usual, $\mu(-)$ denotes minimal number of generators of ideals (or modules) over a given local ring.

\begin{Definition} \rm
Let $R$ be a local ring. An ideal $L \subseteq R$ is said to have the \textit{Rees property} if $\mu(L) \ge \mu(J)$ for every ideal $J$ of $R$ containing $L$.
\end{Definition}

\begin{Proposition} \label{propnotrees}
Let $(R, \mathfrak{m})$ be a local ring with  ${\rm depth}(R)>0$ and infinite residue field, and let $I$ be an ideal of $R$. If $\mathfrak{d}_{3\mathfrak{m}}(I)\geq 1$, then $I \mathfrak{m}^{\mathfrak{d}_{3\mathfrak{m}}(I)-1}$ cannot have the Rees property.
\end{Proposition}

\begin{proof} Since ${\mathfrak m}$ contains a regular element, the number $\mathfrak{d}_{3\mathfrak{m}}(I)$ makes sense.
Now suppose $I \mathfrak{m}^{\mathfrak{d}_{3\mathfrak{m}}(I)-1}$ has the Rees property. Then $\mu\left( I \mathfrak{m}^{\mathfrak{d}_{3\mathfrak{m}}(I)-1} \right) \ge \mu(J)$ for every ideal $J$ containing $I \mathfrak{m}^{\mathfrak{d}_{3\mathfrak{m}}(I)-1}$. Clearly, there is an equality $$(I \mathfrak{m}^{\mathfrak{d}_{3\mathfrak{m}}(I)} : \mathfrak{m}) \mathfrak{m} = I \mathfrak{m}^{\mathfrak{d}_{3\mathfrak{m}}(I)}.$$ Now, by definition of $\mathfrak{d}_{3\mathfrak{m}}(I)$, we must have $I \mathfrak{m}^{\mathfrak{d}_{3\mathfrak{m}}(I)} : \mathfrak{m} \neq I \mathfrak{m}^{\mathfrak{d}_{3\mathfrak{m}}(I)-1}$, which yields that the inclusion $I \mathfrak{m}^{\mathfrak{d}_{3\mathfrak{m}}(I)-1} \subset I \mathfrak{m}^{\mathfrak{d}_{3\mathfrak{m}}(I)} : \mathfrak{m}$ is strict. Consequently, setting $J := I \mathfrak{m}^{\mathfrak{d}_{3\mathfrak{m}}(I)} : \mathfrak{m}$, we can write
$$\mu (J) = \lambda\left(\frac{J}{ \mathfrak{m}J}\right) 
= \lambda\left(\frac{J}{I \mathfrak{m}^{\mathfrak{d}_{3\mathfrak{m}}(I)}}\right) > \lambda\left( \frac{I \mathfrak{m}^{\mathfrak{d}_{3\mathfrak{m}}(I)-1}}{I \mathfrak{m}^{\mathfrak{d}_{3\mathfrak{m}}(I)}} \right) = \mu\left( I \mathfrak{m}^{\mathfrak{d}_{3\mathfrak{m}}(I)-1} \right),$$ a contradiction. \qed
\end{proof}

\begin{Remark} \rm
There is also the notion of an ideal $L$ having the {\it strong Rees property}, which is $\mu(L) > \mu(J)$ for every ideal $J$ properly containing $L$. In \cite{PWY}, this definition appears for $\mathfrak{m}$-primary ideals, but it can be naturally generalized to arbitrary ideals. Clearly, our Proposition \ref{propnotrees} remains valid if  Rees property is replaced with strong Rees property.
\end{Remark}

\begin{Proposition} \label{propreesdao3}
Let $(R, \mathfrak{m})$ be a local ring with infinite residue field and $\operatorname{depth}(R) > 0$. Let $I$ be an $\mathfrak{m}$-primary ideal of $R$. Then, $I \mathfrak{m}^t$ has the Rees property for all $t \ge \mathfrak{d}_{3\mathfrak{m}}(I)$.
\end{Proposition}

\begin{proof}
Let $J$ be any ideal containing $I \mathfrak{m}^t$. We have an exact sequence 
$$0 \longrightarrow \frac{I \mathfrak{m}^t \cap \mathfrak{m} J}{I \mathfrak{m}^{t+1}} \longrightarrow \frac{I \mathfrak{m}^t}{I \mathfrak{m}^{t+1}} \longrightarrow \frac{J}{\mathfrak{m} J} \longrightarrow \frac{J}{I \mathfrak{m}^t + \mathfrak{m} J} \longrightarrow 0,$$ which gives
$$\lambda\left( \frac{I \mathfrak{m}^t \cap \mathfrak{m} J}{I \mathfrak{m}^{t+1}} \right) = \mu(I \mathfrak{m}^t) - \mu(J) + \lambda\left( \frac{J}{I \mathfrak{m}^t + \mathfrak{m} J} \right).$$ Now, observe that
$$\lambda\left( \frac{\mathfrak{m} J}{I \mathfrak{m}^{t+1}} \right) = \lambda\left( \frac{I \mathfrak{m}^t \cap \mathfrak{m} J}{I \mathfrak{m}^{t+1}} \right) + \lambda\left( \frac{\mathfrak{m} J}{I \mathfrak{m}^t \cap \mathfrak{m} J} \right), \quad \mbox{and}$$
$$\lambda\left( \frac{J}{I \mathfrak{m}^t} \right) = \lambda\left( \frac{I \mathfrak{m}^t + \mathfrak{m} J}{I \mathfrak{m}^t} \right) + \lambda\left( \frac{J}{I \mathfrak{m}^t + \mathfrak{m} J} \right).$$
We thus conclude that
$$\lambda\left( \frac{\mathfrak{m} J}{I \mathfrak{m}^{t+1}} \right) - \lambda\left( \frac{J}{I \mathfrak{m}^t} \right) = \mu(I \mathfrak{m}^t) - \mu(J).$$
Now, for $t \ge \mathfrak{d}_{3\mathfrak{m}}(I) = \mathfrak{d}_{1\mathfrak{m}}(I)$ (see Proposition \ref{daoinequality}), there exists $x \in \mathfrak{m} \setminus \mathfrak{m}^2$ such that $I \mathfrak{m}^{t+1} : x = I \mathfrak{m}^t$. Multiplication by $x$ induces an $R$-module homomorphism
$$\varphi: \frac{J}{I \mathfrak{m}^t} \longrightarrow \frac{\mathfrak{m} J}{I \mathfrak{m}^{t+1}}, \quad \overline{y} \mapsto \overline{x y}.$$
If $y \in \ker(\varphi)$, then $x y \in I \mathfrak{m}^{t+1}$ and so $y \in I \mathfrak{m}^{t+1} : x = I \mathfrak{m}^t$. This shows that $\varphi$ is injective, and consequently
$$\mu(I \mathfrak{m}^t) - \mu(J) = \lambda\left( \frac{\mathfrak{m} J}{I \mathfrak{m}^{t+1}} \right) - \lambda\left( \frac{J}{I \mathfrak{m}^t} \right) \ge 0,$$
which proves that $\mu(I \mathfrak{m}^t) \ge \mu(J)$, as desired. \qed
\end{proof}

\begin{Remark}\rm It is easy to see that Proposition \ref{propreesdao3} fails if $I$ is not $\mathfrak{m}$-primary. For instance, in the local ring $R=k[\![X, Y]\!]$ (with $k$ an infinite field), let $I=\langle X \rangle$. Note $\mathfrak{d}_{3\mathfrak{m}}(I)=0$. Then, $I\mathfrak{m}^t\subset \mathfrak{m}^{t+1}$ but $$\mu(I\mathfrak{m}^t)=t+1<t+2=\mu(\mathfrak{m}^{t+1}) \quad \mbox{for\, all} \quad t\geq 0.$$  
    
\end{Remark}

\begin{Corollary}\label{correes_min}
Let $(R, \mathfrak{m})$ be a local ring with infinite residue field and $\operatorname{depth}(R) > 0$. Let $I$ be an $\mathfrak{m}$-primary ideal of $R$ with $\mathfrak{d}_{3\mathfrak{m}}(I)\geq 1$. Then,
$$\mathfrak{d}_{3\mathfrak{m}}(I) = \min \{t \ge 0 \mid I \mathfrak{m}^n \text{ has the Rees property for all } n \ge t \}.$$
\end{Corollary}
\begin{proof}
Set $\gamma := \min \{t \ge 0 \mid I \mathfrak{m}^n \text{ has the Rees property for all } n \ge t \}$. By Proposition~\ref{propreesdao3}, if $t \ge \mathfrak{d}_{3\mathfrak{m}}(I)$, then $I \mathfrak{m}^t$ has the Rees property, which implies $\mathfrak{d}_{3\mathfrak{m}}(I)  \ge \gamma$. On the other hand, Proposition \ref{propnotrees} asserts that $I \mathfrak{m}^{\mathfrak{d}_{3\mathfrak{m}}(I)-1}$ cannot have the Rees property, whence $\mathfrak{d}_{3\mathfrak{m}}(I) - 1 < \gamma$. The result follows. \qed
\end{proof}

\medskip

As an easy byproduct of the above corollary (and the fact that $\mathfrak{d}_{2\mathfrak{m}}(I) \leq \mathfrak{d}_{3\mathfrak{m}}(I)$), we have the following result.

\begin{Corollary} \label{cordao2rees}
Let $(R, \mathfrak{m})$ be a local ring with infinite residue field and $\operatorname{depth}(R) > 0$. Let $I$ be an $\mathfrak{m}$-primary ideal of $R$ with $\mathfrak{d}_{3\mathfrak{m}}(I)\geq 1$. Then, $I \mathfrak{m}^{\mathfrak{d}_{2\mathfrak{m}}(I)+i}$ has the Rees property for every $i \ge 0$ if and only if 
$$\mathfrak{d}_{2\mathfrak{m}}(I) = \mathfrak{d}_{3\mathfrak{m}}(I).$$
\end{Corollary}

\begin{Proposition}
Let $(R, \mathfrak{m})$ be a local ring with infinite residue field. Assume that $\operatorname{depth}(\mathcal{G}(\mathfrak{m}))>0$. Then, 
$$\mathfrak{d}_{1\mathfrak{m}}(\mathfrak{m}^t)=\mathfrak{d}_{2\mathfrak{m}}(\mathfrak{m}^t) = \mathfrak{d}_{3\mathfrak{m}}(\mathfrak{m}^t)=0 \quad \mbox{for\, all}\quad t\geq 1.$$
\end{Proposition}
\begin{proof} Since $R/\mathfrak{m}$ is infinite and $\operatorname{depth}(\mathcal{G}(\mathfrak{m})) \ge 1$, we can choose a general element $x\in \mathfrak{m}\setminus {\mathfrak{m}}^2$ whose initial form $x^*=x+{\mathfrak{m}}^2$ is a nonzerodivisor on $\mathcal{G}(\mathfrak{m})$. Applying \cite[Corollary 2.7]{Valava} we obtain that $x$ is a nonzerodivisor on $R$ and $$\langle x\rangle \cap \mathfrak{m}^{n+1}=x\mathfrak{m}^{n} \quad \mbox{for\, all} \quad n\geq 1.$$
Consequently, $\mathfrak{m}^{n+1}:x=(\mathfrak{m}^{n+1}\cap \langle x\rangle):x=x\mathfrak{m}^{n}:x=\mathfrak{m}^{n}$, where the last equality follows from the regularity of $x$. Hence, $\mathfrak{m}^{n}$ is $\mathfrak{m}$-full for all $n\geq 1$. The result follows. \qed \end{proof}

\begin{Corollary}
Let $(R, \mathfrak{m})$ be a local ring with infinite residue field and $\operatorname{depth}(R) > 0$. Let $I$ be an $\mathfrak{m}$-primary ideal of $R$. If $J \supset I\mathfrak{m}^{\mathfrak{d}_{3\mathfrak{m}}(I)}$, then $\mu(J) = \mu(I\mathfrak{m}^{\mathfrak{d}_{3\mathfrak{m}}(I)})$ if and only if $$\mathfrak{m}J = xJ + I\mathfrak{m}^{\mathfrak{d}_{3\mathfrak{m}}(I)+1}$$ for any element $x\in \mathfrak{m}\setminus \mathfrak{m}^2$ such that $I \mathfrak{m}^{\mathfrak{d}_{3\mathfrak{m}}(I)+1} : x = I \mathfrak{m}^{\mathfrak{d}_{3\mathfrak{m}}(I)}$ {\rm (}recall\, $\mathfrak{d}_{3\mathfrak{m}}(I)=\mathfrak{d}_{1\mathfrak{m}}(I)${\rm )}.
\end{Corollary}

\begin{proof}
From the proof of Proposition \ref{propreesdao3}, we derive
$$\lambda\left(\frac{\mathfrak{m}J}{I\mathfrak{m}^{\mathfrak{d}_{3\mathfrak{m}}(I)+1}}\right) - \lambda\left(\frac{J}{I\mathfrak{m}^{\mathfrak{d}_{3\mathfrak{m}}(I)}}\right) = \mu(I\mathfrak{m}^{\mathfrak{d}_{3\mathfrak{m}}(I)}) - \mu(J).$$
Hence, $\mu(J) = \mu(I\mathfrak{m}^{\mathfrak{d}_{3\mathfrak{m}}(I)})$ if and only if 
$$\lambda\left(\frac{\mathfrak{m}J}{I\mathfrak{m}^{\mathfrak{d}_{3\mathfrak{m}}(I)+1}}\right) = \lambda\left(\frac{J}{I\mathfrak{m}^{\mathfrak{d}_{3\mathfrak{m}}(I)}}\right),$$
which is equivalent to saying that the multiplication map $\varphi$ as in the proof of Proposition \ref{propreesdao3} (with $t=\mathfrak{d}_{3\mathfrak{m}}(I)$)
is an isomorphism. Since the image of $\varphi$ is precisely $(xJ+I\mathfrak{m}^{\mathfrak{d}_{3\mathfrak{m}}(I)+1})/I\mathfrak{m}^{\mathfrak{d}_{3\mathfrak{m}}(I)+1}$, such an isomorphism holds if and only if $\mathfrak{m}J = xJ + I\mathfrak{m}^{\mathfrak{d}_{3\mathfrak{m}}(I)+1}$. \qed
\end{proof}

\begin{Remark} \rm We can define a more general property, relative to an $\mathfrak{m}$-primary ideal $L$, as follows. An $\mathfrak{m}$-primary ideal $I \subseteq (R,\mathfrak{m}, k)$ ($k$ infinite and $\operatorname{depth}(R)>0$) is said to have the \emph{generalized Rees property relative to $L$} if 
$$\lambda\left(\frac{I}{IL}\right) \ge \lambda\left(\frac{J}{JL}\right)$$
for every ideal $J$ of $R$ containing $I$. Note that Proposition \ref{propnotrees}, Proposition \ref{propreesdao3}, Corollary \ref{correes_min}, and Corollary \ref{cordao2rees} remain valid for this generalization and their proofs are completely analogous.
\end{Remark}

\begin{Definition}
\rm Let $(R, \mathfrak{m})$ be a local ring. An ideal $L$ of $R$ is a \textit{Burch ideal} if $L\mathfrak{m} : \mathfrak{m} \neq L : \mathfrak{m}$ (equivalently, $L\mathfrak{m} \neq (L : \mathfrak{m})\mathfrak{m}$).
\end{Definition}

\begin{Lemma}
\label{lemaburch}
Let $(R, \mathfrak{m})$ be a local ring with infinite residue field and $\operatorname{depth}(R) > 0$. Let $I$ be an ideal of $R$ containing a regular element. Then, $I\mathfrak{m}^t$ is a Burch ideal for every $t \ge 1$.
\end{Lemma}
\begin{proof}
According to \cite[Proposition 3.3]{Dao}, for any ideals $I$ and $J$, if $I\mathfrak{m} \nsubseteq J\mathfrak{m}$ then $J + I\mathfrak{m}$ is a Burch ideal. Taking $J = \langle 0\rangle$, it follows that $I\mathfrak{m}$ is Burch. Applying this property inductively to $I\mathfrak{m}^t$, we conclude that $I\mathfrak{m}^t$ is Burch for all $t \ge 1$. \qed
\end{proof}

\begin{Corollary}
Let $(R, \mathfrak{m})$ be a $2$-dimensional regular local ring with infinite residue field, and let $I$ be an $\mathfrak{m}$-primary ideal with $\mathfrak{d}_{3\mathfrak{m}}(I)\geq 1$. Then {\rm (}$\mathfrak{d}_{3\mathfrak{m}}(I) = \mathfrak{d}_{2\mathfrak{m}}(I)$ and{\rm )} we have
$$\left\lfloor \frac{\mu(I\mathfrak{m}^{\mathfrak{d}_{2\mathfrak{m}}(I) + 1})}{2} \right\rfloor +1\le \mu(I\mathfrak{m}^{\mathfrak{d}_{2\mathfrak{m}}(I)}) \le \mu(I\mathfrak{m}^{\mathfrak{d}_{2\mathfrak{m}}(I) + 1}).$$
\end{Corollary}

\begin{proof}
Since $R$ is a 2-dimensional regular local ring, \cite[Proposition 4.4]{Dao}  shows that $\mathfrak{d}_{2\mathfrak{m}}(I) = \mathfrak{d}_{3\mathfrak{m}}(I)$. By Corollary \ref{cordao2rees}, $I\mathfrak{m}^{\mathfrak{d}_{2\mathfrak{m}}(I)+1}$ satisfies the Rees property, which yields $\mu(I\mathfrak{m}^{\mathfrak{d}_{2\mathfrak{m}}(I)}) \le \mu(I\mathfrak{m}^{\mathfrak{d}_{2\mathfrak{m}}(I) + 1})$. Furthermore, Lemma \ref{lemaburch} implies that $I\mathfrak{m}^{\mathfrak{d}_{2\mathfrak{m}}(I)}$ is a Burch ideal. Thus, \cite[Lemma 6.1]{DTR} gives $2\mu(I\mathfrak{m}^{\mathfrak{d}_{2\mathfrak{m}}(I)}) > \mu(I\mathfrak{m}^{\mathfrak{d}_{2\mathfrak{m}}(I) + 1})$, which in turn yields the floor lower bound. \qed
\end{proof}

\medskip

Explicit computations led us to the following question:

\begin{Question}\rm In the setting above, is it true that $\mu(I\mathfrak{m}^{\mathfrak{d}_{2\mathfrak{m}}(I) + 1})=\mu(I\mathfrak{m}^{\mathfrak{d}_{2\mathfrak{m}}(I)})+1$\,?
    
\end{Question}

\section{Behavior under flat local maps, and Hanes' conjecture}

In this last section, we study the behavior of Dao numbers along local extensions of Cohen--Macaulay local rings with finite flat dimension.
The inspiration comes from a conjecture (which in \cite[p.\,14]{KC} was attributed to D. Hanes \cite{Hanes}) on the monotonicity of the reduction number of the maximal ideals in such extensions, assuming flatness. In fact we shall confirm a special case of the conjecture, using an approach by means of Dao numbers.

\begin{Conjecture}\rm (D. Hanes)\label{HC} Let $(R, \mathfrak{m}) \subset (S,\mathfrak{n})$ be a flat local extension of Cohen--Macaulay local rings with infinite residue fields. Then, $$r(\mathfrak{m})\leq r(\mathfrak{n}).$$

\end{Conjecture}

As far as we know, the most relevant confirmed case of the conjecture is when  the associated graded ring
$\mathcal{G}(\mathfrak{m})$ is Cohen--Macaulay (see \cite[Corollary 3.3]{KC}). 

It is worth mentioning, {\it en passant}, that flat local extensions have long played an important role in the study of multiplicities and reduction-theoretic invariants. For instance, building on Lech's notion of independent sequences, Hanes studied $\mathfrak m$-primary ideals generated by such sequences and obtained estimates with applications to Lech's conjecture for flat local extensions (for details, see \cite{Hanes}).

Given a local ring $R$, we denote by ${\rm fd}_R(-)$ the flat dimension of $R$-modules. For instance, if $R\subseteq S$ is a flat local extension then ${\rm fd}_R(S)=0$.

\begin{Proposition}\label{flatdim}
Let $(R,\mathfrak m)\longrightarrow(S,\mathfrak n)$ be a local homomorphism of non-Artinian Cohen--Macaulay local rings with
 infinite residue fields and ${\rm fd}_R(S)<\infty$. Let $I$ be a minimal reduction of
$\mathfrak m$ such that $IS$ is a minimal reduction of $\mathfrak n$ {\rm(}equivalently, $IS$ is a reduction that can be minimally generated by ${\rm dim}(S)$ elements{\rm )}.
If $\mathcal{G}(\mathfrak{m})$ is Cohen--Macaulay, then
$$\mathfrak{d}_{3\mathfrak m}(I)\leq \mathfrak{d}_{3\mathfrak n}(IS).$$
\end{Proposition}

\begin{proof} As in this case ${\rm depth}(\mathcal{G}(\mathfrak{m}))={\rm dim}(R)>0$, \cite[Remark 1.6]{Rossi-Swanson} gives $s(\mathfrak{m})=1$ and therefore $\mathfrak{d}_{3\mathfrak{m}}(I)=r_{I}(\mathfrak{m})=r(\mathfrak{m})$,
where the first (resp.\,second) equality follows from Proposition \ref{propdaoalpha} (resp.\,Proposition \ref{propbuchsbaum}). Now, since $\operatorname{fd}_{R}(S)< \infty$ and $\mathcal{G}(\mathfrak{m})$ is Cohen--Macaulay, we can apply \cite[Corollary 3.3]{KC} to obtain $r(\mathfrak{m})\le r(\mathfrak{n})$. As $IS$ is a minimal reduction of $\mathfrak{n}$, Proposition \ref{propdaoalpha} yields $r_{IS}(\mathfrak{n})\le \mathfrak{d}_{3\mathfrak{n}}(IS)$. We thus conclude $$\mathfrak{d}_{3\mathfrak{m}}(I)=r(\mathfrak m)\le r(\mathfrak n)\le r_{IS}(\mathfrak{n})\le \mathfrak{d}_{3\mathfrak{n}}(IS),$$ as asserted. \qed
\end{proof}

\begin{Remark}\label{minred}\rm In the case of a flat  map  $\varphi :(R,\mathfrak m)\longrightarrow(S,\mathfrak n)$ 
satisfying $\mathfrak{m}S=\mathfrak{n}$, it is easy to see that if $I$ is a minimal reduction of $\mathfrak{m}$ then $IS$ is a minimal reduction of $\mathfrak{n}$ (we assume that the residue field of $S$ is infinite). Indeed, first note $IS$ is a reduction of $\mathfrak{m}S$. Let us show its minimality. As $I$ is a parameter ideal, we can write $I=\langle a_{1}, \dots, a_{d}\rangle$, with $\mu(I)=d:={\rm dim}(R)$. Thus, its extension $IS=\langle \varphi(a_{1}), \dots, \varphi(a_{d})\rangle$ satisfies $\mu(IS)\le d$. On the other hand, since $\varphi$ is flat and $\mathfrak{n}=\mathfrak{m}S$, we have $\operatorname{dim}(S)=d$. Because $IS$ is $\mathfrak{n}$-primary, it follows that  $d=\operatorname{ht}_{S}(IS)\le \mu(IS)$. Therefore, $\mu(IS)=d$. 
Since $IS$ is generated by $d=\ell(\mathfrak{n})$ elements, its minimality (as a reduction of  $\mathfrak{n}$) follows. For instance, this holds automatically when $S=\widehat{R}$, the $\mathfrak{m}$-adic completion of $R$.
\end{Remark}

\begin{Example}\rm 
 Let $k$ be an infinite field and consider the local extension
$$R=k[\![X]\!] \subset S=\dfrac{k[\![X,Y]\!]}{\langle Y^2-XY\rangle }
$$
with maximal ideals $\mathfrak m=\langle X\rangle$ and $\mathfrak n=\langle X,Y\rangle S$, respectively. Note that $S$ is a free $R$-module (with basis $\{1,Y\}$) and hence $R\subset S$ is a flat extension. Clearly, $\mathfrak{m}$ admits no proper reduction, so that $r(\mathfrak m)=0$, whereas
$\mathfrak n^2=(\mathfrak{m} S)\mathfrak n,
$ and hence $\mathfrak{m}S$ is a minimal reduction of $\mathfrak n$ with $r_{\mathfrak{m}S}(\mathfrak n)=1$.
Moreover, $$\mathcal{G}(\mathfrak m)\cong k[X]
\quad\text{and}\quad
\mathcal{G}(\mathfrak n)\cong k[X,Y]/\langle Y^2-XY\rangle,$$ which are
 Cohen--Macaulay. So, \cite[Remark 1.6]{Rossi-Swanson} gives $s(\mathfrak{m})=s(\mathfrak{n})=1$ and now Proposition \ref{propdaoalpha} forces $\mathfrak{d}_{3\mathfrak{m}}(\mathfrak{m})=r(\mathfrak{m}) $ and $\mathfrak{d}_{3\mathfrak{n}}(\mathfrak{m}S)=r_{\mathfrak{m}S}(\mathfrak{n})$. Therefore $$\mathfrak{d}_{3\mathfrak m}(\mathfrak{m})=0<1=\mathfrak{d}_{3\mathfrak n}(\mathfrak{m}S).$$
\end{Example}

Next we consider the case where $\mathcal{G}(\mathfrak{m})$ is not necessarily Cohen--Macaulay. 

\begin{Proposition}
\label{Goku}
Let $(R,\mathfrak{m})\rightarrow (S,\mathfrak{n})$ be a flat local homomorphism of non-Artinian Cohen--Macaulay local rings with infinite residue fields. Suppose $\operatorname{depth}(\mathcal{G}(\mathfrak{m}))>0$. If $I$ is a reduction of $\mathfrak{m}$ such that $IS$ is a reduction of $\mathfrak{n}$ and  $I\cap \mathfrak{m}^{\mathfrak{d}_{3\mathfrak{m}}(I)}=I\mathfrak{m}^{\mathfrak{d}_{3\mathfrak{m}}(I)-1}$, then $$\mathfrak{d}_{3\mathfrak{m}}(I)\le\mathfrak{d}_{3\mathfrak{n}}(IS).$$
\end{Proposition}
\begin{proof}  Set $a:=\mathfrak{d}_{3\mathfrak{m}}(I)$, which trivially we may assume to be positive. First we claim that $\mathfrak{m}^{a}\not \subseteq I$. Suppose the contrary. Then $
\mathfrak m^a=I\cap\mathfrak m^a=I\mathfrak m^{a-1}
$. The condition $\operatorname{depth}(\mathcal{G}(\mathfrak{m}))>0$ forces $s(\mathfrak{m})=1$ by \cite[Remark 1.6]{Rossi-Swanson}. Now \cite[Lemma 2.2 (iii)]{Mafi} ensures that $\mathfrak{m}^{n+1}:\mathfrak{m}=\mathfrak{m}^{n} $ for every $n\ge 1$, and Proposition \ref{propdaoalpha} gives $a=r_{I}(\mathfrak{m})$. Consequently,
$$(I\mathfrak{m}^{a-1})\mathfrak{m}:\mathfrak{m}=\mathfrak{m}^{a+1}:\mathfrak{m}=\mathfrak{m}^{a}=I\mathfrak{m}^{a-1},$$ that is,  $I\mathfrak{m}^{a-1}$ is weakly $\mathfrak{m}$-full, a contradiction. Set $\mathfrak{I}:=\left(\dfrac{\mathfrak{m}^{a}+I}{I}\right)\otimes_{R}S$. Since $S$ is (faithfully) flat as an $R$-module, we have a short exact sequence
$$0\longrightarrow I\otimes_{R}S\longrightarrow (\mathfrak{m}^{a}+I)\otimes_{R} S\longrightarrow \mathfrak{I}\longrightarrow 0.$$
Notice that $IS\cong I\otimes_RS$ and $(\mathfrak{m}^{a}+I)\otimes_{R}S\cong (\mathfrak{m}^{a}+I)S=\mathfrak{m}^{a}S+IS$, and so the above sequence becomes
$$0\longrightarrow IS\longrightarrow \mathfrak{m}^{a}S+IS\longrightarrow \mathfrak{I}\longrightarrow 0.$$
Since $\mathfrak{m}^{a}\not \subseteq I$, it follows that $\mathfrak{I}\neq 0$, which implies $\mathfrak{m}^{a}S\not \subseteq IS$. We have $$\mathfrak{m}^{a}S\subset \mathfrak{n}^{a}\not\subseteq IS.$$ Now consider $b=\mathfrak{d}_{3\mathfrak{n}}(IS)$.  Proposition \ref{propdaoalpha} gives  $r_{IS}(\mathfrak{n})\le b$ and consequently $\mathfrak{n}^{b+1}=(IS)\mathfrak{n}^{b}\subset IS$. If $a\ge b+1$, then $\mathfrak{n}^{a}\subset \mathfrak{n}^{b+1}\subset IS$, which is a contradiction. Therefore $a\leq b$, as asserted.  \qed  
\end{proof}

\medskip

Now we are able to state our contribution concerning Hanes' conjecture.

\begin{Corollary}\rm 
\label{Vegeta} Conjecture \ref{HC} is true (with ${\rm dim}(S)\geq 2$) if the following three conditions are satisfied: $\operatorname{depth}(\mathcal{G}(\mathfrak{m}))>0$, $\mathcal{G}(\mathfrak{n})$ is almost Cohen--Macaulay, and there exists a reduction $I$ of ${\mathfrak m}$ such that $IS$ is a minimal reduction of $\mathfrak{n}$ satisfying the equality $I\cap \mathfrak{m}^{\mathfrak{d}_{3\mathfrak{m}}(I)}=I\mathfrak{m}^{\mathfrak{d}_{3\mathfrak{m}}(I)-1}.$
\end{Corollary}
\begin{proof} We have ${\rm dim}(R)={\rm dim}(\mathcal{G}(\mathfrak{m}))\geq {\rm depth}(\mathcal{G}(\mathfrak{m}))>0$ and  ${\rm dim}(S)\geq 2$, so $R$ and $S$ are not Artinian. Now, Proposition  
\ref{Goku} yields $\mathfrak{d}_{3\mathfrak{m}}(I)\le\mathfrak{d}_{3\mathfrak{n}}(IS).$
Note $\operatorname{depth}(\mathcal{G}(\mathfrak{m}))\geq 1$ implies  $s(\mathfrak{m})=1$ by \cite[Remark 1.6]{Rossi-Swanson}, and hence $\mathfrak{d}_{3\mathfrak{m}}(I)=r_I(\mathfrak{m})$ by Proposition \ref{propdaoalpha}. Analogously, because  $\operatorname{depth}(\mathcal{G}(\mathfrak{n}))\geq {\rm dim}(S)-1\geq 1$ we have $\mathfrak{d}_{3\mathfrak{n}}(IS)=r_{IS}(\mathfrak{n})$. Thus, $r(\mathfrak{m})\leq r_I(\mathfrak{m})\leq r_{IS}(\mathfrak{n})$. Finally, note $r_{IS}(\mathfrak{n})=r(\mathfrak{n})$ since $\mathcal{G}(\mathfrak{n})$ is almost Cohen--Macaulay (apply Proposition \ref{propbuchsbaum} for $(S, \mathfrak{n})$). The result follows.
\qed \end{proof}

\begin{Remark}\rm If ${\rm dim}(S)=2$, then the hypothesis on $\mathcal{G}(\mathfrak{n})$ reduces to $\operatorname{depth}(\mathcal{G}(\mathfrak{n}))>0$. Now we just want to point out that there exist examples showing that the conditions  $\operatorname{depth}(\mathcal{G}(\mathfrak{m}))>0$ and $\operatorname{depth}(\mathcal{G}(\mathfrak{n}))>0$
are independent of each other (even in the setting of Conjecture \ref{HC}), although they are equivalent in the case ${\mathfrak m}S=\mathfrak{n}.$ To show the latter assertion, first let $K:=R/\mathfrak{m}$ and $L:=S/\mathfrak{n}$. By flatness and the equality ${\mathfrak m}S=\mathfrak{n}$, we can write
$$\frac{{\mathfrak n}^j}{{\mathfrak n}^{j+1}}=\frac{{\mathfrak m}^jS}{{\mathfrak m}^{j+1}S}\cong \frac{{\mathfrak m}^j}{{\mathfrak m}^{j+1}}\otimes_RS\cong \frac{{\mathfrak m}^j}{{\mathfrak m}^{j+1}}\otimes_K(K\otimes_RS)\cong \frac{{\mathfrak m}^j}{{\mathfrak m}^{j+1}}\otimes_KL.$$ We thus derive $\mathcal{G}(\mathfrak{n})\cong \mathcal{G}(\mathfrak{m})\otimes_KL$ as graded algebras (and notice that, trivially, the extension $K\subset L$ is faithfully flat). It  follows that ${\rm depth}(\mathcal{G}(\mathfrak{m}))={\rm depth}(\mathcal{G}(\mathfrak{n}))$, which yields the claim. Finally, by Remark \ref{minred}, the condition ${\mathfrak m}S=\mathfrak{n}$ automatically yields that $IS$ is a minimal reduction of ${\mathfrak n}$ whenever $I$ is a minimal reduction of ${\mathfrak m}$.
\end{Remark}

We close the paper with a detailed illustration of Proposition
\ref{Goku} and Corollary \ref{Vegeta}.

\begin{Example}\rm Consider the local ring $A=\mathbb{Q}[\![t^8,t^9,t^{13},t^{23}]\!]$
and let $\mathfrak q=\langle t^8,t^9,t^{13},t^{23}\rangle
$ be its maximal ideal. We have $\mathfrak q^5= t^8\mathfrak q^4,
$ whereas
$\mathfrak q^4\neq  t^8 \mathfrak q^3$
since $t^{36}\in\mathfrak q^4\setminus t^8\mathfrak q^3$.
Hence $r_{\langle t^8\rangle}(\mathfrak q)=4$. Moreover, $\langle t^8\rangle\cap\mathfrak q^4
=t^8\mathfrak q^3$. Set $$(R, \mathfrak{m}):=(A[\![X]\!], \langle t^8,t^9,t^{13},t^{23}, X\rangle),$$ which is a 2-dimensional Cohen--Macaulay local ring, and let $I=\langle t^8,X\rangle \subset R$.
Since $\mathfrak m^n=\sum_{i=0}^{n}\mathfrak q^{\,n-i}X^i$ for all $n\geq 1$, the above computations imply
$ \mathfrak m^5=I\mathfrak m^4$ and
$\mathfrak m^4\neq I\mathfrak m^3$.
Consequently, $r_I(\mathfrak m)=4$.

Now, pick an element $f\in I\cap \mathfrak{m}^{4}$. Since $\mathfrak{m}^{4}=\sum_{i=0}^{4}\mathfrak{q}^{4-i}X^i$, we can write $f=p+Xq$, where $p \in \mathfrak{q}^4$ and $q \in \mathfrak{m}^3$. From $f\in I$ we get $f=p+Xq=t^{8}a+bX$, with $a,b \in R$. Letting $X=0$ (with a slight abuse of notation) gives $p\in \langle t^{8}\rangle\cap \mathfrak{q}^{4}=t^{8}\mathfrak{q}^{3}$ in $A$. Consequently, $f\in t^{8}\mathfrak{q}^{3}R+X\mathfrak{m}^{3}\subset I\mathfrak{m}^{3}$. This shows $$I\cap \mathfrak{m}^{4}=I\mathfrak{m}^{3}.$$
Let us denote by $X^{*}$ the initial form of $X$ in
$\mathfrak m/\mathfrak m^2$, and by $(t^8)^*$ the initial form of $t^8$ in $\mathfrak q/\mathfrak q^2$. Then
$\mathcal{G}({\mathfrak m})
\cong
\mathcal{G}({\mathfrak q})[X^*].$
Now, $(t^8)^*$ is a parameter of $\mathcal{G}({\mathfrak q})$ but
$(t^8)^*(t^{23})^*=0,$
because $t^8t^{23}=t^{31}\in\mathfrak q^3$ and $t^{23}\notin\mathfrak q^2$. So,
$\operatorname{depth}(\mathcal{G}({\mathfrak q}))=0$
and hence $\operatorname{depth}(\mathcal{G}({\mathfrak m}))=1>0$ (note $\mathcal{G}({\mathfrak m})$ is not Cohen--Macaulay). In particular, $s(\mathfrak m)=1$ by \cite[Remark 1.6]{Rossi-Swanson}, thus yielding $\mathfrak{d}_{3\mathfrak m}(I)=r_I(\mathfrak m)$ by Proposition \ref{propdaoalpha}. So, $\mathfrak{d}_{3\mathfrak m}(I)=4$. We now define
$$S:=\frac{R[Z]}
     {\langle Z^2-t^8Z-X^2\rangle}.$$
Since the defining polynomial is monic in $Z$, we have $S\cong R\oplus RZ$
as $R$-modules. Thus $R\to S$ is finite free of rank two,
and in particular faithfully flat.
Moreover, $S/\mathfrak mS\cong
\mathbb Q[Z]/\langle Z^2\rangle,$
so $S$ is local with maximal ideal $\mathfrak n:=\mathfrak mS+\langle Z\rangle $.
Since $S$ is finite free over the Cohen--Macaulay ring $R$,
it follows that $S$ is Cohen--Macaulay and $\dim (S)=2$.

Next, consider the extended ideal $IS=\langle t^8,X\rangle S$. In $S$,
the element $Z$ satisfies $Z^2-t^8Z-X^2=0$, with $-t^8\in IS$ and
$-X^2\in (IS)^2$. Hence $Z$ is integral over $IS$. Since $I$ is a reduction of
$\mathfrak m$, the ideal $\mathfrak mS$ is integral over $IS$.
Therefore $\mathfrak n$ is integral over $IS$, and consequently \cite[Corollary 1.2.5]{HUNE} ensures that $IS$ is a reduction of $\mathfrak n$. From
$\mu(IS)=2=\dim (S)=\ell(\mathfrak n)$ it follows that $IS$ is a minimal reduction of $\mathfrak{n}$.

Using the relation $Z^2=t^8Z+X^2,$ we obtain $\mathfrak n^j=
\mathfrak m^j\oplus \mathfrak m^{j-1}Z$ whenever $j\geq 1$.
Consequently, from the identification $S=R\oplus RZ$ we derive 
$$IS\,\mathfrak n^j=I\mathfrak m^j\oplus I\mathfrak m^{j-1}Z \quad \mbox{for\,all} \quad j\geq 1,$$ which yields that $\mathfrak n^{j+1}=IS\,\mathfrak n^j$ if and only if
$$\mathfrak m^{j+1}=I\mathfrak m^j
\qquad\text{and}\qquad
\mathfrak m^j=I\mathfrak m^{j-1}.$$
Since $r_I(\mathfrak m)=4$, these two equalities are seen to hold
simultaneously for the first time when $j=5$. This shows that $r_{IS}(\mathfrak n)=5.$ Furthermore,
$$\mathcal{G}({\mathfrak n})\cong
\frac{\mathcal{G}({\mathfrak m})[T]}
{\left\langle T^2-(t^8)^*T-(X^*)^2\right\rangle},$$
and since the defining polynomial is monic in $T$, it follows that
$\mathcal{G}({\mathfrak n})$ is a free $\mathcal{G}({\mathfrak m})$-module
(with basis $\{1,T\}$). Therefore,
$$\operatorname{depth}(\mathcal{G}({\mathfrak n}))
= \operatorname{depth}(\mathcal{G}({\mathfrak m}))
=1={\rm dim}(S)-1.$$
Thus $\mathcal{G}({\mathfrak n})$ is almost Cohen--Macaulay and in particular $
s(\mathfrak n)=1$ by \cite[Remark 1.6]{Rossi-Swanson}.
It follows by Proposition \ref{propdaoalpha} that $\mathfrak d_{3\mathfrak n}(IS)=r_{IS}(\mathfrak n)=5.$
Since both $\mathcal{G}({\mathfrak m})$ and $\mathcal{G}({\mathfrak n})$ are almost Cohen--Macaulay, Proposition \ref{propbuchsbaum} ensures that the reduction numbers $r(\mathfrak m)$ and $r(\mathfrak n)$ are independent. 
We conclude that $$r(\mathfrak m)=\mathfrak{d}_{3\mathfrak m}(I)
=4<5= \mathfrak{d}_{3\mathfrak n}(IS)=r(\mathfrak n).$$

\end{Example}

\bigskip

\noindent{\bf Acknowledgements.} The first author was partially supported by CNPq (grants 406377/2021-9, 313357/2023-4 and 408698/2023-3).

\end{document}